\documentclass[11pt,leqno,letterpaper]{article}
\usepackage[margin=1.15in]{geometry}
\usepackage{amsmath,amsbsy,amssymb,amsthm}
\usepackage{graphicx}
\usepackage{tikz}
\usetikzlibrary{arrows.meta,decorations.markings}
\usepackage{microtype}
\usepackage[colorlinks=true,linkcolor=blue!50!black,citecolor=blue!50!black,urlcolor=blue!50!black]{hyperref}
\newcommand{\dd}{\mathrm{d}}
\newcounter{assump}
\renewcommand{\theassump}{S}
\newcounter{cond}
\renewcommand{\thecond}{C\arabic{cond}}

\numberwithin{equation}{section}
\numberwithin{figure}{section}
\numberwithin{table}{section}
\theoremstyle{plain}
\newtheorem{theorem}{Theorem}[section]
\newtheorem{lemma}[theorem]{Lemma}
\newtheorem{corollary}[theorem]{Corollary}
\newtheorem{proposition}[theorem]{Proposition}

\theoremstyle{definition}
\newtheorem{remark}[theorem]{Remark}

\hypersetup{pdftitle={Error Estimates for Line Integrals of Mimetically Interpolated Vector Fields on Two-Dimensional Quadrilateral Meshes},
  pdfauthor={Alexander Pletzer, Timothy C. Andrews},
  pdfkeywords={line integral, error analysis}}

\title{Error Estimates for Line Integrals of Mimetically Interpolated Vector Fields on Two-Dimensional Quadrilateral Meshes}
\author{Alexander Pletzer\thanks{Research and Education Advanced Network New Zealand (REANNZ)}
  \and Timothy C. Andrews\thanks{Department of Climate and Space Sciences and Engineering, University of Michigan, Ann Arbor, MI, USA.}}
\date{}

\begin{document}
\maketitle
\begin{abstract}
Lowest-order mimetic interpolation reconstructs a vector field on a quadrilateral mesh from the line integrals stored along the cell edges (the Arakawa D grid).
The reconstructed field is only first-order accurate pointwise, and its tangential component is constant along each edge, yet we show that its line integrals converge quadratically.
We estimate the error of the line integral of the interpolated field along an arbitrary path that crosses many cells. The error is the sum of two end-point terms, which are $O(h^2)$ in the cell size $h$ and
vanish for paths between vertices, and of one vorticity term for each visited cell, which is $O(h^3)$. A path crossing $O(1/h)$ cells therefore has an error of second order.
For a closed path the interpolated circulation of an irrotational field vanishes exactly, and for a gradient field the error reduces to the difference of the bilinear
interpolation errors at the end points. Numerical experiments on a smooth curvilinear mesh, a mesh with a crease, a polar mesh and the cubed sphere confirm second-order convergence for open and closed paths and reproduce
the cell-by-cell decomposition of the error.
\end{abstract}
\bigskip

\section{Introduction}
\label{sec:intro}
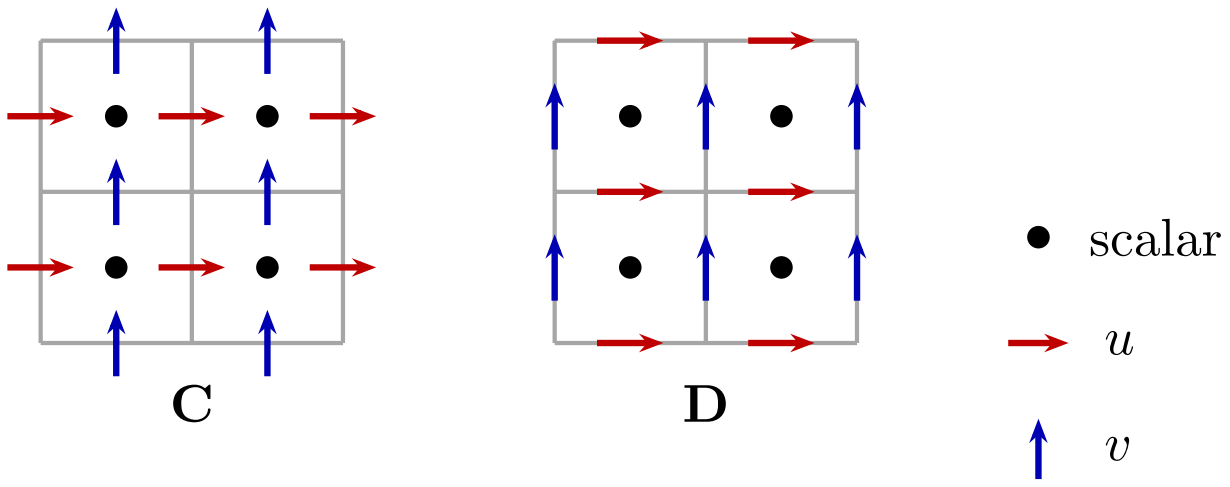
\begin{figure}[ht]
\centering
\begin{tikzpicture}[
  >={Stealth[length=1.6mm]},
  cell/.style={gray!70, thick},
  T/.style={circle, fill=black, inner sep=1.5pt},
  U/.style={red!75!black, very thick, ->},
  V/.style={blue!70!black, very thick, ->},
  ttl/.style={font=\small\bfseries}]
  \newcommand{\blk}[1]{\draw[cell] (0,0) grid (2,2);}
  \begin{scope}
    \blk{}
    \foreach \x in {0.5,1.5} \foreach \y in {0.5,1.5} \node[T] at (\x,\y) {};
    \foreach \x in {0,1,2} \foreach \y in {0.5,1.5} \draw[U] (\x-0.22,\y) -- (\x+0.22,\y);
    \foreach \x in {0.5,1.5} \foreach \y in {0,1,2} \draw[V] (\x,\y-0.22) -- (\x,\y+0.22);
    \node[ttl] at (1,-0.4) {C};
  \end{scope}
  \begin{scope}[shift={(3.4,0)}]
    \blk{}
    \foreach \x in {0.5,1.5} \foreach \y in {0.5,1.5} \node[T] at (\x,\y) {};
    \foreach \x in {0.5,1.5} \foreach \y in {0,1,2} \draw[U] (\x-0.22,\y) -- (\x+0.22,\y);
    \foreach \x in {0,1,2} \foreach \y in {0.5,1.5} \draw[V] (\x,\y-0.22) -- (\x,\y+0.22);
    \node[ttl] at (1,-0.4) {D};
  \end{scope}
  \begin{scope}[shift={(6.6,-0.9)}, font=\small]
    \node[T] at (0,1.6) {}; \node[right] at (0.2,1.6) {scalar};
    \draw[U] (-0.2,0.9) -- (0.2,0.9); \node[right] at (0.3,0.9) {$u$};
    \draw[V] (0,0.0) -- (0,0.4); \node[right] at (0.3,0.2) {$v$};
  \end{scope}
\end{tikzpicture}
\caption{Arakawa C and D staggerings on a block of $2\times2$ cells. Dots mark the scalars at
the cell centres; the red and blue arrows mark where the components $u$ and $v$ are stored. On the C grid, each component is stored on the edges to
which it is normal (fluxes), and on the D grid on the edges to which it is tangential (line integrals).}
\label{fig:arakawa}
\end{figure}

Numerical weather prediction and climate models discretise the equations of
motion on grids on which the prognostic variables are not all stored at the same
location. The choice of such a \emph{staggering} was classified by Arakawa and
Lamb~\cite{Arakawa-Lamb77} and affects the representation of
wave propagation~\cite{konor2018impacts,Konor-Randall2018b}, geostrophic adjustment and the conservation properties of
the discrete operators~\cite{Staniforth-Thuburn2012}. 
Of particular interest here are the Arakawa C and D grids (Fig. \ref{fig:arakawa}),
for which the velocity vector field's components are not colocated. 
On the C grid, the velocity components are stored on the
cell faces (edges in two dimensions) to which they are normal, so that each component is the flux through a face and the divergence of a cell is obtained exactly from the differences of its face values,
without averaging or interpolation; for a fluid of nearly constant density this is the net flow of mass across the faces of the cell. The D grid is the C grid
rotated by $90^\circ$: the components are stored on the edges to which they are
tangential, i.e.\ each component is proportional to the line integral
along an edge, a circulation, and the vorticity of a cell, that is its circulation, is obtained exactly from the sum of its four edge values by Stokes' theorem.
Different models may use different staggerings, because each makes a different derived quantity easy to compute.
For example, the FV3 dynamical core of the Geophysical Fluid Dynamics Laboratory, which runs on a gnomonic cubed sphere mesh~\cite{Sadourny1972,chen2021lmars}, prefers the D grid for this reason: it stores
its prognostic horizontal wind on the D grid, as surface-tangential components, following the discretisation of Lin and Rood~\cite{Lin-Rood1997},
and computes the cell-mean absolute vorticity without averaging or interpolation; the C-grid winds are only used, over a half time step, to compute time-centred fluxes~\cite{harris2021scientific_FV3_doc}.

The Arakawa classification was formulated for rectangular grids, but it carries over
to curvilinear grids and to other cell types, such as triangles, by
describing each variable through the geometric entity it represents rather than
through its position relative to grid axes. Examples of this are C grids on triangular and
Voronoi (primarily hexagonal) meshes~\cite{Zangl-et-al2015,Skamarock-et-al2012}, and the general TRiSK scheme for polygons~\cite{Thuburn-et-al2009,Ringler-et-al2010}.
On a curvilinear or unstructured grid, the components along the coordinate directions are no longer aligned with
a fixed pair of axes. The C grid is then defined by attaching to each cell face
(an edge in two dimensions) the \emph{flux} of the vector field through that face, that is,
the integral of its normal component. The D grid is defined by attaching to each cell edge the
\emph{line integral} of its tangential component along that edge, the circulation. Only
the incidence between the data and the cell boundaries matters, so the definitions apply
unchanged to quadrilaterals, triangles and other polygons, and, in three dimensions, to fluxes
through faces and line integrals along edges. In the language of differential forms, the C grid stores
a discrete 2-form and the D grid a discrete 1-form in three dimensions.
On simplices, that is triangles and tetrahedra, this is the setting of the forms introduced by
Whitney~\cite{Whitney57}, whose degrees of freedom are precisely fluxes through faces and line integrals along edges.
The lowest-order Raviart--Thomas elements~\cite{Raviart-Thomas77}, whose degrees of freedom are fluxes, are the finite
element counterpart of the C grid~\cite{Cotter-Shipton2012}, and N\'ed\'elec's edge elements~\cite{Nedelec80}, whose degrees of freedom are
circulations, that of the D grid.
Bossavit~\cite{Bossavit1988} brought Whitney forms to finite element computations in electromagnetism,
Hiptmair~\cite{Hiptmair2002} reviews them as discrete differential forms, and Cotter~\cite{cotter2023compatible} describes
their application for geophysical fluid dynamics.

Exchanging data between models, comparing model output with observations, and
post-processing for visualisation all require vector fields to be remapped
from one staggering to another, or from one grid to another, e.g.~\cite{jones1999first,Herrington-et-al2019}. Standard
component-wise interpolation does not preserve the geometric meaning of the
data. Mimetic interpolation methods have therefore been developed to remap
vector fields whose components are not colocated~\cite{Pletzer-Fillmore2015,
PletzerHayek2019,Pletzer-Behrens-Little2022}. These methods treat the field
as a differential form, with edge data representing line integrals and face
data representing fluxes, and conserve fluxes through cell faces and line integrals along cell edges, and hence the circulation (vorticity) of every cell. Mimetic interpolation has been shown to enable the computation of more physically consistent finite-time Lyapunov exponents near boundaries for C-grid winds~\cite{pletzer2026mimetic}. 
Vector reconstructions on staggered grids have also been compared for semi-Lagrangian advection, where the interpolated velocity is used to compute trajectories~\cite{Wang-Zhao-Fringer2011,Peixoto-Barros2014};
these studies concern the reconstruction of the vector at points, whereas we estimate the error of line integrals.

In atmosphere and ocean models, grids are typically two-dimensional in the horizontal and extruded in the vertical into a stack of layers or levels. The horizontal grid is a
two-dimensional, usually curvilinear, mesh on the sphere, such as a longitude--latitude grid or a cubed sphere, and the horizontal wind is stored layer by layer on this mesh, using one of the
staggerings above, whereas the vertical velocity is treated separately; in FV3, for instance, the horizontal wind components are D-grid quantities of each layer~\cite{lin2004vertically} and the vertical velocity is a cell-mean
value~\cite{harris2021scientific_FV3_doc}. A path that stays within a layer is a path on the horizontal mesh. We therefore focus on the two-dimensional horizontal mesh, on which the
D-grid components are line integrals along edges and the vorticity of a cell is its circulation. In three dimensions the circulations are those around the faces of a cell, and the extension to
extruded meshes is left for future work.

The aim of this paper is to estimate the numerical error arising when
computing the line integral of a mimetically interpolated, D-grid vector field
over a given path on a two-dimensional quadrilateral mesh. One may expect the line integral to
inherit an $O(h)$ error from the use of lowest-order basis functions, which are constant
in one direction and linearly varying in the other; Bendall and Wimmer~\cite{Bendall-Wimmer2023} describe the
presence of an $O(h)$ error in a transport scheme when using lowest-order Raviart--Thomas elements.
However, we prove that, under a scaling condition on each cell, the error of the line integral is $O(h^2)$, for a characteristic cell length $h$
and a path of fixed length that crosses $O(1/h)$ cells. The error is the sum of two end-point terms, which are $O(h^2)$, and of one vorticity term for each visited cell, which is $O(h^3)$.
This second-order accuracy can be attributed to an exact representation of the circulation around a cell and along an edge,
which is inherent to the use of the mimetic interpolation method.
We then show the second-order convergence through numerical experiments on a smooth curvilinear mesh, on a mesh with a crease, on a polar mesh with a field whose vorticity diverges at the pole,
and on the cubed sphere, whose cube corners are irregular vertices.

The paper is organised as follows. Section~\ref{sec:cell} introduces the interpolant and the scaling condition, Section~\ref{sec:error} proves the error estimates,
Section~\ref{sec:numerics} reports the numerical experiments, and Section~\ref{sec:conclusions} concludes.

\section{Mimetic interpolation of edge data on a quadrilateral cell}
\label{sec:cell}

\subsection{Setting and assumptions}
\begin{figure}[ht]
\centering
\begin{tikzpicture}[scale=2.6,
  >={Stealth[length=2.2mm]},
  edge/.style={very thick, postaction={decorate},
    decoration={markings, mark=at position 0.56 with {\arrow{>}}}},
  corner/.style={circle, fill=black, inner sep=1.3pt},
  lab/.style={font=\small}]
  \fill[gray!8] (0,0) rectangle (1,1);
  \draw[edge] (0,0) -- (1,0) node[midway, below=3pt, lab] {$e_0$:\ $\alpha_0$};
  \draw[edge] (1,0) -- (1,1) node[midway, right=3pt, lab] {$e_1$:\ $\alpha_1$};
  \draw[edge] (0,1) -- (1,1) node[midway, above=3pt, lab] {$e_2$:\ $\alpha_2$};
  \draw[edge] (0,0) -- (0,1) node[midway, left=3pt, lab] {$e_3$:\ $\alpha_3$};
  \node[corner, label={[lab]below left:$\mathbf{x}_0$}] at (0,0) {};
  \node[corner, label={[lab]below right:$\mathbf{x}_1$}] at (1,0) {};
  \node[corner, label={[lab]above right:$\mathbf{x}_2$}] at (1,1) {};
  \node[corner, label={[lab]above left:$\mathbf{x}_3$}] at (0,1) {};
  \draw[->, thin] (0.4,0.4) -- (0.62,0.4) node[right, lab] {$\xi^1$};
  \draw[->, thin] (0.4,0.4) -- (0.4,0.62) node[above, lab] {$\xi^2$};
\end{tikzpicture}
\caption{Reference cell. Edges point in the direction of increasing $\xi^1$ ($e_0,e_2$) or $\xi^2$
($e_1,e_3$); $\alpha_i$ is the exact line integral of $v$ along $e_i$.}
\label{fig:cell}
\end{figure}
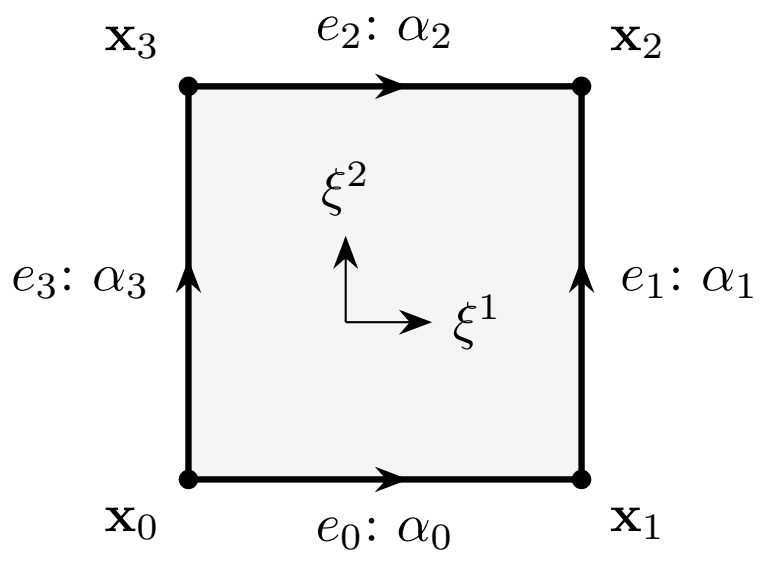

Let $S$ be an oriented surface with area form $\mu$ (for us, the sphere), and let $v=\sum_iv_i\,\dd x^i$ be a smooth 1-form on $S$, where $x^i$ are the Cartesian coordinates of the ambient space ($i=1,2$ for a planar mesh, $i=1,2,3$ for the sphere).
Its exterior derivative $\zeta=\dd v$ is the vorticity 2-form. The surface is covered by quadrilateral cells $\hat K$ of size $h$. Each cell is the
image of the reference square $K=[0,1]^2$ under a map $\mathbf x(\xi^1,\xi^2)$, $(\xi^1,\xi^2)\in K$, i.e.\ $0\le\xi^1,\xi^2\le1$. We assume that $\mathbf x$ maps the interior of
$K$ orientation-preservingly onto the interior of the cell, so that
\begin{equation}\label{eq:J}
  \mathbf x^*\mu=J\,\dd\xi^1\wedge\dd\xi^2,\qquad J>0\ \text{in the interior of }K,
\end{equation}
with $\wedge$ the wedge (exterior) product; on the boundary of $K$, $J$ may vanish, for instance where an edge collapses to a point.
The corners of the cell are $\mathbf x_0=\mathbf x(0,0)$, $\mathbf x_1=\mathbf x(1,0)$, $\mathbf x_2=\mathbf x(1,1)$ and $\mathbf x_3=\mathbf x(0,1)$, numbered as in
Fig.~\ref{fig:cell}.
Throughout, $\partial_i=\partial/\partial\xi^i$ ($i=1,2$) denotes the partial derivative with respect to the reference coordinate $\xi^i$, whereas derivatives with respect to the Cartesian coordinates are written $\partial_{x^i}$. For a multi-index $\beta=(\beta_1,\beta_2)$ with non-negative integer entries $\beta_1,\beta_2\ge0$, we write $\partial^\beta=\partial_1^{\beta_1}\partial_2^{\beta_2}$ and
$|\beta|=\beta_1+\beta_2$; the same notation is used for the multi-indices $\gamma$, $\delta$ below.

The four edges of $\hat K$ are the images of the sides of $K$, numbered and oriented as in
Fig.~\ref{fig:cell}: $e_0$ ($\xi^2=0$) and $e_2$ ($\xi^2=1$) point in the direction of increasing $\xi^1$,
and $e_1$ ($\xi^1=1$) and $e_3$ ($\xi^1=0$) in the direction of increasing $\xi^2$. The \emph{edge data} are the
exact line integrals
\begin{equation}\label{eq:alpha}
  \alpha_i=\int_{e_i}v,\qquad i=0,\dots,3 .
\end{equation}
The edge data are intrinsic: they are integrals of a 1-form along oriented curves, so they do not depend on the coordinates used to describe $v$ or on the parametrisation of the edge. In particular they can be computed, or estimated by quadrature, in the original physical space, by integrating $v_i\,\dd x^i$ along the edge, or in the reference square through the pull-back below, with the same result.
The mimetic (lowest-order Whitney) interpolant is the 1-form
\begin{equation}\label{eq:Ih}
  v_h=\sum_{i=0}^3\alpha_i\,\phi^i,
\end{equation}
where the Whitney forms are
\begin{equation}\label{eq:phi}
  \phi^0=(1-\xi^2)\,\dd\xi^1,\;\;
  \phi^1=\xi^1\,\dd\xi^2,\;\;
  \phi^2=\xi^2\,\dd\xi^1,\;\;
  \phi^3=(1-\xi^1)\,\dd\xi^2 .
\end{equation}
The Whitney forms $\phi^i$ are dual to the edges,
\begin{equation}\label{eq:dual}
  \int_{e_j}\phi^i=\delta^i_j,
\end{equation}
with $\delta^i_j$ the Kronecker delta, so that \eqref{eq:Ih} is the expansion of $v_h$ in the dual basis, with the edge data as coefficients. Throughout, $\zeta_h=\dd v_h$,
computed cell by cell.

Integrals of forms commute with pull-back, $\int_Cv=\int_{\mathbf x^{-1}(C)}\mathbf x^*v$, and so does the exterior derivative. Everything below is therefore computed on
$K$: we identify a path in $\hat K$ with its preimage in $K$, and on each cell write
\begin{equation}\label{eq:pullback}
  \mathbf x^*v=u_1\,\dd\xi^1+u_2\,\dd\xi^2 ,
\end{equation}
with $u_1,u_2$ functions on $K$ (the covariant components of $v$), and
\begin{equation}\label{eq:pullbackzeta}
  \mathbf x^*\zeta=\dd(u_1\,\dd\xi^1+u_2\,\dd\xi^2)=\rho\,\dd\xi^1\wedge\dd\xi^2,\qquad \rho:=\partial_1 u_2-\partial_2 u_1 .
\end{equation}
The function $\rho$ is the density of the vorticity 2-form
with respect to the reference area $\dd\xi^1\wedge\dd\xi^2$; if $\zeta=\hat\rho\,\mu$, where $\hat\rho$ is the density of the vorticity 2-form with respect to the area form $\mu$ of the surface, then $\rho=J\hat\rho$. Only the pull-back along $\mathbf x$ is used, never a push-forward, so $\mathbf x$ need not be invertible on the closed cell: a path in $\hat K$ is lifted to a path in $K$, and the lift is unique in the interior. If the path meets a collapsed edge, where many points of $K$ map to one point of $\hat K$, any two lifts differ by traversing that edge, along which $\mathbf x^*v$ and its interpolant $v_h$ below both vanish ($\mathbf x$ is constant there and the edge datum is zero), so the integrals do not depend on the choice of lift. The line integral of $v$ along a curve
$\xi^1(t),\xi^2(t)$ in the cell is $\int(u_1\,\dot\xi^1+u_2\,\dot\xi^2)\,\dd t$.

In terms of $u_1$ and $u_2$, the edge data \eqref{eq:alpha} are
\[
\begin{aligned}
\alpha_0&=\int_0^1u_1(\xi^1,0)\,\dd\xi^1, & \alpha_2&=\int_0^1u_1(\xi^1,1)\,\dd\xi^1,\\
\alpha_3&=\int_0^1u_2(0,\xi^2)\,\dd\xi^2, & \alpha_1&=\int_0^1u_2(1,\xi^2)\,\dd\xi^2 .
\end{aligned}
\]

We use the following condition on the mesh and the field, which we call the scaling assumption.

\begin{description}
\item[\refstepcounter{assump}(\theassump)\label{as:scaling} Scaling of the pulled-back field.] There is a constant $M$, independent of $h$ and of the cell, such that on every cell
\[
  |\partial^\gamma u_1|,\;|\partial^\gamma u_2|\le M\,h^{1+|\gamma|}\qquad\text{for all multi-indices }|\gamma|\le2 .
\]
It says that the edge integrals are $O(h)$ and
that the field, pulled back to the reference square, is smooth on the scale of the cell. It involves no lower bound on the Jacobian: $J$ may vanish on
the boundary of $K$, as it does at a collapsed edge such as the pole of a longitude--latitude grid (Section~\ref{sec:pole}).
It is the only property of the pair (mesh, field) used in the estimates below. It holds for smooth meshes and smooth fields (Lemma~\ref{lem:suff}), but it is weaker than those conditions and also holds in some cases where they fail (Section~\ref{sec:pole}).
\end{description}

Throughout, $\kappa$ denotes a constant that depends only on $M$ (in particular not on $h$ or on the cell); its value may change from one occurrence to the next.

\begin{lemma}[Vorticity density]\label{lem:rho}
Under (\ref{as:scaling}) there is a constant $\kappa$, depending only on $M$, such that
\[
  |\partial^\gamma\rho|\le \kappa\,h^{2+|\gamma|}\qquad(|\gamma|\le1).
\]
\end{lemma}
\begin{proof}
$\partial^\gamma\rho=\partial^{\gamma+\nu_1}u_2-\partial^{\gamma+\nu_2}u_1$, where $\nu_1,\nu_2$ are the unit multi-indices, and $|\gamma+\nu_k|\le2$. By (\ref{as:scaling}) each term is bounded by $Mh^{1+|\gamma|+1}$, so $\kappa=2M$.
\end{proof}

\begin{lemma}[Sufficient conditions]\label{lem:suff}
Assume that the cell maps and the field satisfy the following two conditions, with the same constant $M$.
\begin{description}
\item[\refstepcounter{cond}(\thecond)\label{cond:maps} Smooth cell maps.] There is a constant $M$, independent of $h$ and of the cell, such that on every cell
\[
  |\partial^{\beta}\mathbf x|\le M\,h^{|\beta|}\qquad\text{for all multi-indices }1\le|\beta|\le3 ,
\] where the derivatives are with respect to $\xi^1,\xi^2$, and $|\cdot|$ is the Euclidean norm of a vector.
\item[\refstepcounter{cond}(\thecond)\label{cond:field} Smooth field.] The pulled-back components are then $u_j=\sum_i(v_i\circ\mathbf x)\,\partial_jx^i$, $j=1,2$. There is a constant $M$, independent of $h$ and of the cell, such that $v_i\in C^2$ and
\[
  |\partial_x^{\alpha}v_i|\le M\qquad\text{for all $i$ and all multi-indices }|\alpha|\le2 ,
\]
where $\partial_x^\alpha$ denotes partial derivatives with respect to the Cartesian coordinates.
\end{description}
Then (\ref{as:scaling}) holds with a constant depending only on $M$ and on the dimension of the ambient space.
\end{lemma}
\begin{proof}
Since $u_1=\sum_i(v_i\circ\mathbf x)\,\partial_1 x^i$, the Leibniz rule expresses $\partial^\gamma u_1$ through
$\partial^{\gamma'}(v_i\circ\mathbf x)\;\partial^\delta\partial_1 x^i$ with $\gamma'+\delta=\gamma$, and, by the chain rule, $\partial^{\gamma'}(v_i\circ\mathbf x)$ is a sum of terms
$(\partial_x^\alpha v_i)\circ\mathbf x\;\partial^{\beta_1}x^{j_1}\cdots\partial^{\beta_k}x^{j_k}$ with $|\alpha|=k$, $\beta_1+\dots+\beta_k=\gamma'$ and $|\beta_l|\ge1$. Hence $\partial^\gamma u_1$ is a finite sum,
with coefficients depending only on $\gamma$ and on the dimension, of terms
\[
(\partial_x^\alpha v_i)\circ\mathbf x\;\;\partial^{\beta_1}x^{j_1}\cdots\partial^{\beta_k}x^{j_k}\;\;\partial^{\delta}\partial_1 x^i ,
\qquad \beta_1+\dots+\beta_k+\delta=\gamma,\quad k=|\alpha|\le|\gamma|\le2 .
\]
By (\ref{cond:field}), $|\partial_x^\alpha v_i|\le M$; by (\ref{cond:maps}), and since a component of a vector is bounded by its Euclidean length, each term is bounded by
\[
M\prod_{l=1}^k M\,h^{|\beta_l|}\;\,M\,h^{|\delta|+1}=M^{k+2}h^{|\gamma|+1}.
\]
Here $|\delta|+1\le3$, as (\ref{cond:maps}) requires. The argument for $u_2$ is the same.
\end{proof}

\begin{remark}[On (\ref{cond:maps})]
Here $\partial^\beta\mathbf x$ is the vector of mixed partial derivatives of $\mathbf x$. For a cell with straight edges in $\mathbf x$ space, that is, a quadrilateral on which $\mathbf x$ is the bilinear map of its four corners, the only non-vanishing derivatives are $\partial_1\mathbf x$,
$\partial_2\mathbf x$ and the constant
\begin{equation}\label{eq:defect}
  \partial_1\partial_2\mathbf x=\mathbf x_0-\mathbf x_1+\mathbf x_2-\mathbf x_3 ,
\end{equation}
so (\ref{cond:maps}) says that the edges have length $O(h)$
and that the cell is a parallelogram up to $O(h^2)$:
\begin{equation}\label{eq:parallelogram}
  |\mathbf x_0-\mathbf x_1+\mathbf x_2-\mathbf x_3|\le Mh^2 .
\end{equation}
Indeed, $\partial_1\partial_2\mathbf x$
vanishes exactly when $\mathbf x_0+\mathbf x_2=\mathbf x_1+\mathbf x_3$, that is, when the cell is a parallelogram, so that $|\partial_1\partial_2\mathbf x|$ measures the departure from one.
This is not implied by the bound on the edges: a trapezoid whose edges have length $\sim h$ has $|\partial_1\partial_2\mathbf x|\sim h$. (\ref{cond:maps}) is a condition on each cell
separately: no smoothness across cell edges is required, so a mesh that is only continuous ($C^0$) across panel edges satisfies it (Section~\ref{sec:crease}).
Meshes obtained, panel by panel, by mapping a uniform grid of mesh width $h$ through a fixed smooth map, such as a cubed-sphere grid, satisfy (\ref{cond:maps}), and so do
the cells of a longitude--latitude grid, including those at the poles. The condition on $\partial_1\partial_2\mathbf x$ cannot be dropped. It enters through
$\partial_2 u_1=\sum_{i,j}(\partial_{x^j}v_i)\,\partial_2 x^j\,\partial_1 x^i+\sum_iv_i\,\partial_1\partial_2 x^i$, whose second term is of the size of $|\partial_1\partial_2\mathbf x|$,
and similarly for $\partial_1 u_2$. If $|\partial_1\partial_2\mathbf x|\sim h$, the derivatives of $\rho$ are $O(h^2)$ instead of $O(h^3)$, the vorticity error per cell is $O(h^2)$ instead of $O(h^3)$, and
in the worst case the sum over a long path is $O(h)$. It is, however, needed only on all but a few of the cells met by the path: a cell where it fails adds
$O(h^2)$ to the error, so that a bounded number of such cells does not change the order (Theorem~\ref{thm:long}).
\end{remark}

\subsection{Three properties of the interpolant}

\begin{lemma}\label{lem:facts}
On every cell the interpolant \eqref{eq:Ih} has the following properties.
\begin{enumerate}
\item[\rm(F1)] \emph{Exactness on edges.} $\int_{e_j}v_h=\alpha_j$ for $j=0,\dots,3$. Hence
$E(e_j)=0$, where $E$ is the error functional \eqref{eq:E} below, and the pull-back of $v_h$ to an edge shared by two
cells is the same from both sides.
\item[\rm(F2)] \emph{Constant vorticity density.} $\zeta_h=\dd v_h=\rho_h\,\dd\xi^1\wedge\dd\xi^2$ with the constant
\begin{equation}\label{eq:c}
  \rho_h:=\alpha_0+\alpha_1-\alpha_2-\alpha_3=\iint_{K}\rho\,\dd\xi^1\,\dd\xi^2 .
\end{equation}
The vorticity 2-form of the interpolant has a constant density with respect to the reference area, whereas its scalar
density $\hat\rho_h=\rho_h/J$ with respect to $\mu$ is not constant. Consequently $\iint_{\hat K}(\zeta-\zeta_h)=0$, and
\begin{equation}\label{eq:rhoc}
  \iint_{K}|\rho-\rho_h|\,\dd\xi^1\,\dd\xi^2\le \kappa\,h^3 .
\end{equation}
\item[\rm(F3)] \emph{Covariant components.} $v_h=v_{h,1}\,\dd\xi^1+v_{h,2}\,\dd\xi^2$ with $v_{h,1}=(1-\xi^2)\alpha_0+\xi^2\alpha_2$ independent of $\xi^1$ and
$v_{h,2}=(1-\xi^1)\alpha_3+\xi^1\alpha_1$ independent of $\xi^2$.
\end{enumerate}
\end{lemma}
\begin{proof}
(F3) is the definition \eqref{eq:Ih} read off in the basis $\dd\xi^1,\dd\xi^2$. Integrating $v_{h,1}\,\dd\xi^1$ along $\xi^2=0,1$ and $v_{h,2}\,\dd\xi^2$ along $\xi^1=0,1$ gives (F1); equivalently, the duality \eqref{eq:dual}.
Next, $\dd\phi^0=\dd\phi^1=\dd\xi^1\wedge\dd\xi^2$ and $\dd\phi^2=\dd\phi^3=-\dd\xi^1\wedge\dd\xi^2$, so $\dd v_h=\rho_h\,\dd\xi^1\wedge\dd\xi^2$ by the definition of $\rho_h$ in \eqref{eq:c}.
By Stokes' theorem on $K$, whose boundary is $e_0+e_1-e_2-e_3$,
$\iint_{K}\rho\,\dd\xi^1\,\dd\xi^2=\int_{K}\dd v=\oint_{\partial K}v=\rho_h$, the last step by the definition of $\rho_h$ in \eqref{eq:c},
which proves the first part of (F2). The second follows because $\zeta-\zeta_h=(\rho-\rho_h)\,\dd\xi^1\wedge\dd\xi^2$, and the bound from the fact that $\rho_h$
is the mean of $\rho$ on $K$: for every $p\in K$, $|\rho(p)-\rho_h|\le\sup_{q\in K}|\rho(p)-\rho(q)|\le\sqrt2\,\|\nabla\rho\|_\infty\le \kappa\,h^3$ by Lemma~\ref{lem:rho}, and $|K|=1$.
\end{proof}

\begin{remark}
(F2) is the conservation property of mimetic interpolation: $\dd v_h$ is the cellwise mean of $\dd v$, so the interpolated field has the same circulation
around every cell, hence the same integrated vorticity, as the exact field. The \emph{pointwise} vorticity error
is nevertheless $O(h)$ relative to $\rho=O(h^2)$; it is the size $O(h^3)$ of the integrated error that matters below.
\end{remark}

\section{Line integral error}
\label{sec:error}

For a piecewise $C^1$ path $C$ lying in the mesh, the quantity of interest is
\begin{equation}\label{eq:E}
  E(C)=\int_Cv-\int_Cv_h=\int_C(v-v_h) ,
\end{equation}
where $v_h$ is the cellwise interpolant \eqref{eq:Ih}. This is well defined because, by (F1), the
pull-back of $v_h$ to a cell edge is determined by the edge datum alone and is therefore the same from both
adjacent cells; the part of $v_h$ transverse to the edge may jump. $E$ is additive under concatenation
and $E(-C)=-E(C)$. Mimetic interpolation is invariant under changes of coordinates, since the
data $\alpha_i$ are; the reference coordinates are used only to carry out the estimates.

\subsection{Three building blocks}

The error of a closed loop in a single cell is the vorticity error over the enclosed region; every estimate below reduces to this fact (Lemma~\ref{lem:loop}).
Paths are not assumed to lie in a simply connected region: all arguments are local to a cell, and
since (\ref{as:scaling}) is a condition on each cell, paths may cross regions of the mesh with lower differentiability with no reduction in order; we show this for 
crossing a crease in Section~\ref{sec:crease} and cubed-sphere panel edges in Section~\ref{sec:cubed}.

\begin{lemma}[Error of a loop in a cell]\label{lem:loop}
Let $L$ be a simple closed piecewise $C^1$ loop in the closed cell $\hat K$, enclosing the region $\hat R$, with preimage $R\subset K$. Then
\begin{equation}\label{eq:loop}
  E(L)=s\iint_{R}(\rho-\rho_h)\,\dd\xi^1\,\dd\xi^2,\qquad s=\begin{cases}+1&\text{if $L$ is counter-clockwise,}\\-1&\text{if $L$ is clockwise,}\end{cases}
\end{equation}
(with respect to the orientation of $S$) and consequently
$|E(L)|\le\kappa\,h^3$ by \eqref{eq:rhoc}.
\end{lemma}
\begin{proof}
The 1-form $w=v-v_h$ is smooth on $\hat K$ and $\dd w=\zeta-\zeta_h$, whose pull-back is $(\rho-\rho_h)\,\dd\xi^1\wedge\dd\xi^2$ by (F2). Stokes' theorem on $R$ gives $E(L)=\oint_Lw=\pm\iint_{R}(\rho-\rho_h)\,\dd\xi^1\dd\xi^2$ with the sign of the orientation.
The bound is \eqref{eq:rhoc}.
\end{proof}

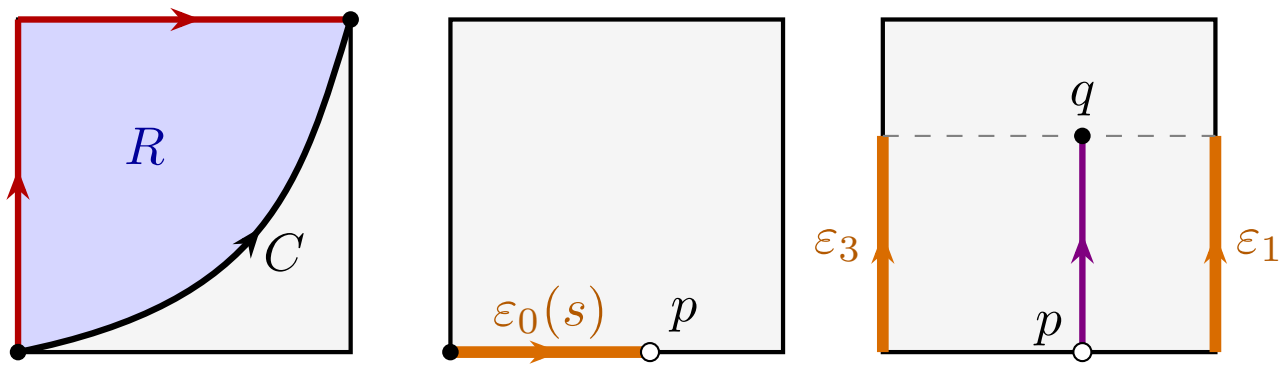
\begin{figure}[ht]
\centering
\begin{tikzpicture}[scale=2.2,
  >={Stealth[length=2mm]},
  mid/.style={postaction={decorate},
    decoration={markings, mark=at position 0.55 with {\arrow{>}}}},
  corner/.style={circle, fill=black, inner sep=1.1pt},
  open/.style={circle, draw, fill=white, inner sep=1.2pt},
  lab/.style={font=\small}]
  \begin{scope}
    \draw[thick, fill=gray!8] (0,0) rectangle (1,1);
    \fill[blue!16] (0,0) .. controls (0.75,0.15) and (0.85,0.5) .. (1,1) -- (0,1) -- cycle;
    \draw[red!70!black, very thick, mid] (0,0) -- (0,1);
    \draw[red!70!black, very thick, mid] (0,1) -- (1,1);
    \draw[black, very thick, mid] (0,0) .. controls (0.75,0.15) and (0.85,0.5) .. (1,1);
    \node[corner] at (0,0) {}; \node[corner] at (1,1) {};
    \node[lab, blue!60!black] at (0.38,0.62) {$R$};
    \node[lab] at (0.80,0.30) {$C$};
    \node[lab] at (0.5,-0.22) {(a) Prop.~\ref{prop:corner}: $O(h^3)$};
  \end{scope}
  \begin{scope}[shift={(1.3,0)}]
    \draw[thick, fill=gray!8] (0,0) rectangle (1,1);
    \draw[orange!85!black, line width=2.2pt, mid] (0,0) -- (0.6,0);
    \node[corner] at (0,0) {}; \node[open] at (0.6,0) {};
    \node[lab, above right] at (0.6,0) {$p$};
    \node[lab, orange!70!black] at (0.3,0.12) {$\varepsilon_0(s)$};
    \node[lab] at (0.5,-0.22) {(b) Prop.~\ref{prop:edge}: $O(h^2)$};
  \end{scope}
  \begin{scope}[shift={(2.6,0)}]
    \draw[thick, fill=gray!8] (0,0) rectangle (1,1);
    \draw[orange!85!black, line width=2.2pt, mid] (0,0) -- (0,0.65);
    \draw[orange!85!black, line width=2.2pt, mid] (1,0) -- (1,0.65);
    \draw[gray, thin, dashed] (0,0.65) -- (1,0.65);
    \draw[violet, very thick, mid] (0.6,0) -- (0.6,0.65);
    \node[open] at (0.6,0) {}; \node[corner] at (0.6,0.65) {};
    \node[lab, left] at (0.6,0.07) {$p$};
    \node[lab, above] at (0.6,0.65) {$q$};
    \node[lab, orange!70!black, left] at (0,0.32) {$\varepsilon_3$};
    \node[lab, orange!70!black, right] at (1,0.32) {$\varepsilon_1$};
    \node[lab] at (0.5,-0.22) {(c) Prop.~\ref{prop:line}: $O(h^2)$};
  \end{scope}
\end{tikzpicture}
\caption{The three building blocks in the reference cell. (a) A corner-to-corner path (black) is closed by edges (red),
on which the error vanishes; its error is the vorticity error over $R$. (b) Along part of an edge, the error is the
linear-interpolation error of the partial edge integral. (c) Along a coordinate line into the cell, the error is the
blend of the errors along the cropped edges (orange) plus an $O(h^3)$ remainder.}
\label{fig:props}
\end{figure}

The estimates below are illustrated in Fig.~\ref{fig:props}.

\begin{proposition}[Corner to corner]\label{prop:corner}
Let $C\subset \hat K$ be a simple path joining two corners of a cell $\hat K$. Close it with a route $\Gamma\subset\partial \hat K$ along cell
edges, and let $\hat R$ be the region enclosed between $C$ and $\Gamma$ with $R$ its preimage in $K$. Then $E(C)$ is given by \eqref{eq:loop} for the loop $C-\Gamma$, and $|E(C)|\le \kappa\,h^3$.
\end{proposition}
\begin{proof}
$E(\Gamma)=0$ by (F1), and $C-\Gamma$ is a simple loop bounding $\hat R$. Apply Lemma~\ref{lem:loop}; the bound follows from \eqref{eq:rhoc}.
\end{proof}

\begin{remark}[Two ways of closing a corner-to-corner path]\label{rem:twoclose}
A path $C$ from a corner $a$ to a corner $b$ divides $\hat K$ into two pieces, $\hat R$ to the left of $C$ and $\hat R'$ to its right, with $|R|+|R'|=1$ in the reference square.
The boundary of $\hat K$ offers two routes from $a$ to $b$: $\Gamma$, which together with $C$ bounds $\hat R$, and $\Gamma'$, which bounds $\hat R'$ (Fig.~\ref{fig:twoclose}).
Since $E(\Gamma)=E(\Gamma')=0$ by (F1), either route can be used in Lemma~\ref{lem:loop}. The loop $C-\Gamma$ runs counter-clockwise ($s=+1$) and $C-\Gamma'$ clockwise ($s=-1$), so, by \eqref{eq:loop},
\begin{equation}\label{eq:twoclose}
  E(C)=\iint_{R}(\rho-\rho_h)\,\dd\xi^1\dd\xi^2=-\iint_{R'}(\rho-\rho_h)\,\dd\xi^1\dd\xi^2 .
\end{equation}
The two closings enclose different areas but give the same $E(C)$: the integrals of $\rho-\rho_h$ over $R$ and $R'$ have equal absolute value and opposite signs. This is the statement
$\iint_{K}(\rho-\rho_h)=0$ of (F2), since $\rho_h$ in \eqref{eq:c} is the mean of $\rho$. As a consequence, the closing with the smaller piece can always be used,
\[
  |E(C)|\le\min\bigl(|R|,|R'|\bigr)\,\sup_{K}|\rho-\rho_h|\le\tfrac12\sup_{K}|\rho-\rho_h| .
\]
\end{remark}

\begin{figure}[ht]
\centering
\begin{tikzpicture}[scale=2.6,
  >={Stealth[length=2mm]},
  corner/.style={circle, fill=black, inner sep=1.1pt},
  lab/.style={font=\small}]
  \begin{scope}
    \fill[green!45] (0,0) .. controls (0.1,0.6) and (0.5,0.9) .. (1,1) -- (0,1) -- cycle;
    \draw[thick] (0,0) rectangle (1,1);
    \draw[red!70!black, very thick, ->] (1,1) -- (0.5,1) ;
    \draw[red!70!black, very thick] (0.5,1) -- (0,1) -- (0,0.5);
    \draw[red!70!black, very thick, ->] (0,1) -- (0,0.55);
    \draw[black, very thick, ->] (0,0) .. controls (0.1,0.6) and (0.5,0.9) .. (1,1);
    \node[corner, label={[lab]below left:$a$}] at (0,0) {};
    \node[corner, label={[lab]above right:$b$}] at (1,1) {};
    \node[lab] at (0.52,0.70) {$C$};
    \node[lab] at (0.2,0.8) {$R$};
    \node[lab, red!70!black, above] at (0.5,1) {$\Gamma$};
    \node[lab, align=center] at (0.5,-0.42) {(a) $s=+1$ (counter-clockwise)\\ $E(C)=\iint_{R}(\rho-\rho_h)$};
  \end{scope}
  \begin{scope}[shift={(1.8,0)}]
    \fill[blue!30] (0,0) .. controls (0.1,0.6) and (0.5,0.9) .. (1,1) -- (1,0) -- cycle;
    \draw[thick] (0,0) rectangle (1,1);
    \draw[red!70!black, very thick] (0,0) -- (1,0) -- (1,1);
    \draw[red!70!black, very thick, ->] (1,1) -- (1,0.45);
    \draw[red!70!black, very thick, ->] (1,0) -- (0.45,0);
    \draw[black, very thick, ->] (0,0) .. controls (0.1,0.6) and (0.5,0.9) .. (1,1);
    \node[corner, label={[lab]below left:$a$}] at (0,0) {};
    \node[corner, label={[lab]above right:$b$}] at (1,1) {};
    \node[lab] at (0.52,0.70) {$C$};
    \node[lab] at (0.75,0.3) {$R'$};
    \node[lab, red!70!black, below] at (0.5,0) {$\Gamma'$};
    \node[lab, align=center] at (0.5,-0.42) {(b) $s=-1$ (clockwise)\\ $E(C)=-\iint_{R'}(\rho-\rho_h)$};
  \end{scope}
\end{tikzpicture}
\caption{Two ways of closing a corner-to-corner path $C$ in a cell. The two routes $\Gamma,\Gamma'$ along the cell boundary (red) have zero error by (F1); the arrows show the direction in which they are traversed in the loops $C-\Gamma$ and $C-\Gamma'$ (that is, backwards from $b$ to $a$). (a) Closing with $\Gamma$ encloses $R$ to the left of $C$ (counter-clockwise loop, $s=+1$, green). (b) Closing with $\Gamma'$ encloses $R'$ to the right of $C$ (clockwise loop, $s=-1$, blue). The areas differ, but $\iint_{R}(\rho-\rho_h)=-\iint_{R'}(\rho-\rho_h)$ because $\iint_{K}(\rho-\rho_h)=0$, so both give the same $E(C)$.}
\label{fig:twoclose}
\end{figure}

\begin{proposition}[Corner to a point on an edge]\label{prop:edge}
Let $p=\mathbf x(s,0)\in e_0$, $0\le s\le1$, and let $C$ be the part of $e_0$ from $\mathbf x_0$ to $p$. Then
\begin{equation}\label{eq:eps}
  E(C)=\varepsilon_0(s):=F(s)-sF(1)=-\tfrac12\,s(1-s)\,F''(\vartheta),
\end{equation}
for some $\vartheta\in(0,1)$, where $F(s)=\int_0^su_1(\xi^1,0)\,\dd\xi^1$, and
\[
  |\varepsilon_0(s)|\le \kappa\,h^2 .
\]
Analogous statements hold on $e_1,e_2,e_3$, with errors denoted $\varepsilon_1,\varepsilon_2,\varepsilon_3$.
\end{proposition}
\begin{proof}
By (F3), $v_{h,1}(\xi^1,0)=\alpha_0=F(1)$, so $\int_Cv_h=sF(1)$ while $\int_Cv=F(s)$. Thus
$\varepsilon_0(s)$ is the linear interpolation error along edge $e_0$ at point $s\in[0,1]$, which has the stated form.
Finally $F''=\partial_1 u_1(\xi^1,0)=O(h^2)$ by (\ref{as:scaling}), and $\tfrac12s(1-s)\le\tfrac18$.
\end{proof}

\begin{proposition}[Edge point to interior point]\label{prop:line}
Let $C$ run along the coordinate line $\xi^1=q^1$ from $p=\mathbf x(q^1,0)\in e_0$ to $q=\mathbf x(q^1,q^2)$, where $0\le q^1\le1$ and $0<q^2\le1$, and let
$G(\xi^1,\xi^2)=\int_0^{\xi^2}u_2(\xi^1,\tau)\,\dd\tau$. Then
\[
  E(C)=(1-q^1)\,\varepsilon_3(q^2)+q^1\,\varepsilon_1(q^2)\;-\;\tfrac12\,q^1(1-q^1)\,\partial_1^2G(\vartheta,q^2)
\]
for some $\vartheta\in(0,1)$, where $\varepsilon_3(q^2)$ and $\varepsilon_1(q^2)$ are the errors along the cropped edges $e_3$ and $e_1$ from
Proposition~\ref{prop:edge}. The first two terms are $O(h^2)$ and the last is $O(h^3)$, so $|E(C)|\le \kappa\,h^2$. For $q^2=1$ one has
$\varepsilon_1=\varepsilon_3=0$ and $|E(C)|\le \kappa\,h^3$.
\end{proposition}
\begin{proof}
By (F3), $v_{h,2}$ is constant along $C$, so $\int_Cv_h=q^2\bigl[(1-q^1)\alpha_3+q^1\alpha_1\bigr]$, whereas
$\int_Cv=G(q^1,q^2)$. Adding and subtracting $(1-q^1)G(0,q^2)+q^1G(1,q^2)$ gives
\[
  \begin{aligned}
  E(C)&=(1-q^1)\bigl[G(0,q^2)-q^2\alpha_3\bigr]+q^1\bigl[G(1,q^2)-q^2\alpha_1\bigr]\\
  &\quad+\Bigl[G(q^1,q^2)-(1-q^1)G(0,q^2)-q^1G(1,q^2)\Bigr].
  \end{aligned}
\]
The first two brackets are $\varepsilon_3(q^2)$ and $\varepsilon_1(q^2)$ (Proposition~\ref{prop:edge}), and the third is the error of linear
interpolation of $G(\cdot,q^2)$ in $\xi^1$, i.e.\ the stated Cauchy remainder. By (\ref{as:scaling}),
$\partial_1^2G=\int_0^{q^2}\partial_1^2u_2\,\dd\xi^2=O(h^3)$.
\end{proof}

The $O(h^3)$ in the last term arises because the interpolated quantity is itself of size $O(h)$ (a line integral across a cell). This
explains why the error is one order smaller across the cell than along an edge.

Combining the last two propositions, the error along the path from corner $\mathbf x_0$ to $p$ to $q$ is
\[
  \varepsilon_0(q^1)+(1-q^1)\varepsilon_3(q^2)+q^1\varepsilon_1(q^2)+O(h^3),
\]
and any other route from $\mathbf x_0$ to $q$ within the cell differs from it by a term $O(h^3)$ of the type in Proposition~\ref{prop:corner}.
All $O(h^2)$ contributions are therefore partial-edge interpolation errors. 

With the building blocks in a single cell, we now move to considering 
the interpolated error over a path that traverses multiple cells.

\subsection{Paths covering many cells}

Let $C$ be a piecewise $C^1$ path from $A$ to $B$, and let $\hat K_0,\dots,\hat K_n$ be the cells it visits in turn, with $A\in \hat K_0$ and $B\in \hat K_n$. Write $C=C_0+\dots+C_n$, where $C_k\subset \hat K_k$ runs from $p_k$ to $p_{k+1}$ ($p_0=A$, $p_{n+1}=B$) and $p_k$, $1\le k\le n$, is the point where $C$ crosses the edge shared by $\hat K_{k-1}$ and $\hat K_k$ (not at a corner). $N_C=n+1$ is the number of cells visited.
The bound below is stated in terms of $N_C$. For a path of fixed length that crosses the mesh transversally, $N_C=O(1/h)$. It is larger for a path that wiggles back and forth across an edge, and it is $O(1/h^2)$ for a path that visits every cell of the mesh; the bound is then weaker.

The errors on the partial edges at the crossing points cancel between neighbouring cells. This rests on the following fact.

\begin{lemma}[Partial edges]\label{lem:partial}
Let $p$ be a point of an edge $e$ with end points $c^-$ and $c^+$. Then the errors of the two partial edges leaving $p$ are equal,
\[
  E(p\to c^+)=E(p\to c^-)=:\varphi(p),
\]
and $\varphi$ vanishes at the corners. Consequently, for every route $\beta$ along the boundary of a cell from a point $p$ to a point $q$, in either direction around the cell, $E(\beta)=\varphi(p)-\varphi(q)$.
\end{lemma}
\begin{proof}
By (F1), $E(e)=E(c^-\to p)+E(p\to c^+)=0$, and $E(c^-\to p)=-E(p\to c^-)$. A route $\beta$ consists of a partial edge leaving $p$, which contributes $\varphi(p)$, full edges, which contribute $0$ by (F1), and a partial edge arriving at $q$, which contributes $-\varphi(q)$.
If $p$ and $q$ lie on the same edge and $\beta$ is the segment between them, the claim follows from additivity.
\end{proof}

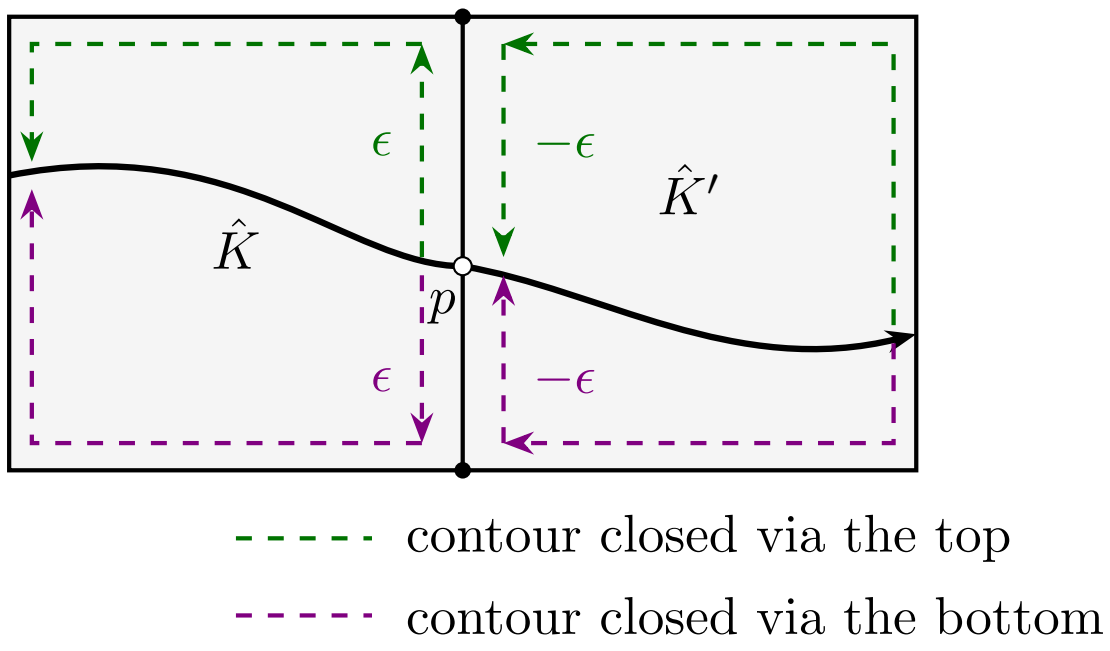
\begin{figure}[ht]
\centering
\begin{tikzpicture}[scale=3.0,
  >={Stealth[length=2mm]},
  corner/.style={circle, fill=black, inner sep=1.1pt},
  open/.style={circle, draw, fill=white, inner sep=1.2pt},
  lab/.style={font=\small},
  top/.style={green!45!black, dashed, thick},
  bot/.style={violet, dashed, thick}]
  \fill[gray!8] (0,0) rectangle (2,1);
  \draw[thick] (0,0) rectangle (2,1);
  \draw[thick] (1,0) -- (1,1);
  \draw[black, very thick] (0,0.65) .. controls (0.5,0.75) and (0.75,0.45) .. (1,0.45);
  \draw[black, very thick, ->] (1,0.45) .. controls (1.3,0.4) and (1.6,0.2) .. (2,0.3);
  \draw[top, ->] (0.91,0.47) -- (0.91,0.94);
  \draw[top, ->] (0.91,0.94) -- (0.05,0.94) -- (0.05,0.68);
  \draw[bot, ->] (0.91,0.43) -- (0.91,0.06);
  \draw[bot, ->] (0.91,0.06) -- (0.05,0.06) -- (0.05,0.62);
  \draw[top, ->] (1.95,0.32) -- (1.95,0.94) -- (1.09,0.94);
  \draw[top, ->] (1.09,0.94) -- (1.09,0.47);
  \draw[bot, ->] (1.95,0.28) -- (1.95,0.06) -- (1.09,0.06);
  \draw[bot, ->] (1.09,0.06) -- (1.09,0.43);
  \node[open] at (1,0.45) {};
  \node[lab] at (0.955,0.36) {$p$};
  \node[corner] at (1,1) {};
  \node[corner] at (1,0) {};
  \node[lab] at (0.5,0.5) {$\hat K$};
  \node[lab] at (1.5,0.62) {$\hat K'$};
  \node[lab, green!45!black, left] at (0.89,0.72) {$\epsilon$};
  \node[lab, violet, left] at (0.89,0.2) {$\epsilon$};
  \node[lab, green!45!black, right] at (1.11,0.72) {$-\epsilon$};
  \node[lab, violet, right] at (1.11,0.2) {$-\epsilon$};
  \draw[top] (0.5,-0.15) -- (0.8,-0.15);
  \node[lab, right] at (0.83,-0.15) {contour closed via the top};
  \draw[bot] (0.5,-0.32) -- (0.8,-0.32);
  \node[lab, right] at (0.83,-0.32) {contour closed via the bottom};
\end{tikzpicture}
\caption{Regardless of which side is chosen to close the contour (top or bottom), the error contributions from neighbouring cells cancel.}
\label{fig:cancel}
\end{figure}

Leaving a crossing point along the cell boundary thus costs $\varphi(p)$, and arriving at it costs $-\varphi(p)$, whatever corner is used (Fig.~\ref{fig:cancel}, where $\epsilon=\varphi(p)$). The two cells adjacent to a crossing point close their loops along the boundary, one leaving and the other arriving at the point, and these contributions cancel.

\begin{theorem}[Error of a path]\label{thm:long}
Let $\Gamma_A$ be a route from $A$ to a corner $c_A$ of $\hat K_0$, consisting of a coordinate line followed by a partial edge, and let $\Gamma_B$ be a route from a corner $c_B$ of $\hat K_n$ to $B$, consisting of a partial edge followed by a coordinate line (Propositions~\ref{prop:edge} and~\ref{prop:line}).
Assume that each $C_k$ is a simple arc meeting $\partial \hat K_k$ only at its end points, and that $C_0$ and $C_n$ meet $\Gamma_A$ and $\Gamma_B$, respectively, only at $A$ and $B$. Then
\begin{equation}\label{eq:cells}
  E(C)=\underbrace{E(\Gamma_A)+E(\Gamma_B)}_{O(h^2)}+\sum_{k=0}^n s_k\underbrace{\iint_{R_k}(\rho-\rho_{h,k})\,\dd\xi^1\dd\xi^2}_{O(h^3)\ \text{each}},
\end{equation}
where $\hat R_k$ is the region of $\hat K_k$ enclosed by the loop $L_k$ formed by $C_k$ and a route along $\partial \hat K_k$ (for $k=0$ and $k=n$, also $-\Gamma_A$ and $-\Gamma_B$, respectively, and for $n=0$ both), $s_k=\pm1$ is the orientation of $L_k$, and $\rho_{h,k}$ is the constant \eqref{eq:c} of $\hat K_k$.
Either route along $\partial \hat K_k$ may be used, which changes $\hat R_k$ and $s_k$ but not the sum.
If, moreover, $|\rho|\le Mh^2$ on every cell (this holds, for instance, if $|\partial_1\mathbf x|,|\partial_2\mathbf x|\le Mh$ and the scalar vorticity $\hat\rho$ is bounded, since $J\le|\partial_1\mathbf x||\partial_2\mathbf x|$), and (\ref{as:scaling}) holds on the end cells and on all cells visited except for $N_{\rm bad}$ of them ($N_{\rm bad}=0$ if (\ref{as:scaling}) holds everywhere), then
\begin{equation}\label{eq:long-bound}
  |E(C)|\le \kappa\,h^2\bigl(1+hN_C+N_{\rm bad}\bigr),
\end{equation}
with $\kappa$ depending only on $M$. In particular, the error is $O(h^2)$ if $N_C=O(1/h)$ and $N_{\rm bad}=O(1)$.
\end{theorem}
\begin{proof}
For $1\le k\le n-1$ let $L_k=C_k+\beta_k$, where $\beta_k\subset\partial \hat K_k$ is a route from $p_{k+1}$ to $p_k$. It is a simple loop, so by Lemma~\ref{lem:loop} and Lemma~\ref{lem:partial},
\[
  E(C_k)=E(L_k)-E(\beta_k)=s_k\iint_{R_k}(\rho-\rho_{h,k})-\varphi(p_{k+1})+\varphi(p_k).
\]
For $k=0$ (with $n\ge1$) let $L_0=C_0+\beta_0-\Gamma_A$, with $\beta_0\subset\partial \hat K_0$ a route from $p_1$ to $c_A$; then $E(L_0)=E(C_0)+E(\beta_0)-E(\Gamma_A)$ and $E(\beta_0)=\varphi(p_1)$, so
$E(C_0)=E(L_0)-\varphi(p_1)+E(\Gamma_A)$.
For $k=n$ let $L_n=C_n-\Gamma_B+\beta_n$, with $\beta_n\subset\partial \hat K_n$ a route from $c_B$ to $p_n$, so that $E(\beta_n)=-\varphi(p_n)$ and $E(C_n)=E(L_n)+E(\Gamma_B)+\varphi(p_n)$.
Adding up, the terms $\varphi(p_k)$ cancel in pairs and \eqref{eq:cells} follows. For $n=0$ the single loop $-\Gamma_A+C-\Gamma_B+\beta$, with $\beta$ a route from $c_B$ to $c_A$, gives the same formula.
Changing the route $\beta_k$ to the other route around $\partial \hat K_k$ replaces $\hat R_k$ by $\hat K_k\setminus \hat R_k$ and $s_k$ by $-s_k$, and does not change the sum by Remark~\ref{rem:twoclose}.

The terms $E(\Gamma_A)$, $E(\Gamma_B)$ are $O(h^2)$ by Propositions~\ref{prop:edge} and~\ref{prop:line}. By Lemma~\ref{lem:loop}, each cell where (\ref{as:scaling}) holds contributes at most
$\kappa\,h^3$ by \eqref{eq:rhoc}, and there are at most $N_C$ of them. A bad cell contributes at most
$\iint_{K}|\rho-\rho_h|\le2\sup|\rho|\le2Mh^2$, since $\rho_h$ in \eqref{eq:c} is the mean of $\rho$; there are $N_{\rm bad}$ of them.
\end{proof}

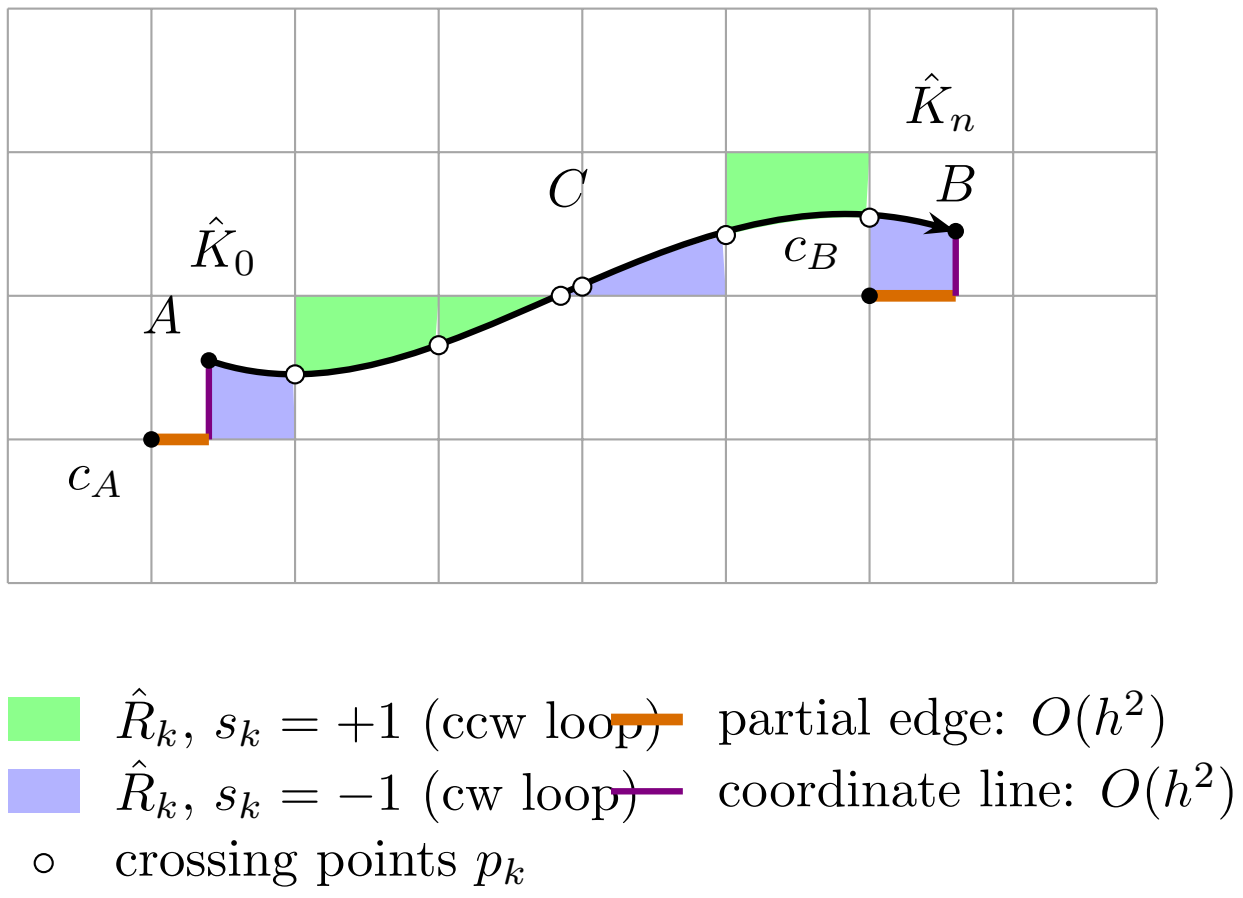
\begin{figure}[ht]
\centering
\begin{tikzpicture}[scale=0.95,
  >={Stealth[length=2mm]},
  corner/.style={circle, fill=black, inner sep=1.1pt},
  open/.style={circle, draw, fill=white, inner sep=1.2pt},
  lab/.style={font=\small}]
  \fill[blue!30] (1.400,1.550) -- (1.431,1.540) -- (1.461,1.530) -- (1.492,1.521) -- (1.523,1.513) -- (1.554,1.505) -- (1.584,1.498) -- (1.615,1.491) -- (1.646,1.485) -- (1.677,1.479) -- (1.707,1.474) -- (1.738,1.470) -- (1.769,1.466) -- (1.800,1.463) -- (1.830,1.460) -- (1.861,1.458) -- (1.892,1.456) -- (1.923,1.454) -- (1.954,1.454) -- (1.985,1.453) -- (2.000,1.000) -- (1.400,1.000) -- cycle;
  \fill[green!45] (2.000,1.453) -- (2.051,1.454) -- (2.102,1.456) -- (2.153,1.460) -- (2.203,1.464) -- (2.254,1.470) -- (2.305,1.476) -- (2.356,1.484) -- (2.408,1.493) -- (2.459,1.503) -- (2.510,1.513) -- (2.561,1.525) -- (2.613,1.538) -- (2.664,1.551) -- (2.715,1.565) -- (2.767,1.580) -- (2.819,1.596) -- (2.870,1.612) -- (2.922,1.629) -- (2.974,1.647) -- (3.000,2.000) -- (2.000,2.000) -- cycle;
  \fill[green!45] (3.000,1.656) -- (3.043,1.671) -- (3.086,1.687) -- (3.129,1.703) -- (3.172,1.719) -- (3.215,1.736) -- (3.259,1.753) -- (3.302,1.770) -- (3.345,1.787) -- (3.389,1.805) -- (3.432,1.823) -- (3.476,1.841) -- (3.520,1.859) -- (3.563,1.878) -- (3.607,1.896) -- (3.651,1.915) -- (3.695,1.934) -- (3.739,1.953) -- (3.784,1.972) -- (3.828,1.991) -- (3.000,2.000) -- cycle;
  \fill[blue!30] (3.850,2.000) -- (3.858,2.003) -- (3.865,2.007) -- (3.873,2.010) -- (3.881,2.013) -- (3.888,2.016) -- (3.896,2.020) -- (3.904,2.023) -- (3.911,2.026) -- (3.919,2.029) -- (3.927,2.033) -- (3.934,2.036) -- (3.942,2.039) -- (3.950,2.042) -- (3.958,2.046) -- (3.965,2.049) -- (3.973,2.052) -- (3.981,2.055) -- (3.988,2.059) -- (3.996,2.062) -- (4.000,2.000) -- cycle;
  \fill[blue!30] (4.000,2.064) -- (4.050,2.085) -- (4.100,2.105) -- (4.150,2.126) -- (4.201,2.147) -- (4.251,2.167) -- (4.302,2.187) -- (4.353,2.207) -- (4.404,2.227) -- (4.455,2.246) -- (4.506,2.265) -- (4.557,2.284) -- (4.609,2.302) -- (4.661,2.320) -- (4.712,2.337) -- (4.764,2.354) -- (4.816,2.370) -- (4.869,2.386) -- (4.921,2.401) -- (4.974,2.416) -- (5.000,2.000) -- (4.000,2.000) -- cycle;
  \fill[green!45] (5.000,2.423) -- (5.050,2.436) -- (5.100,2.448) -- (5.150,2.460) -- (5.200,2.471) -- (5.251,2.481) -- (5.301,2.491) -- (5.352,2.500) -- (5.403,2.509) -- (5.454,2.516) -- (5.505,2.523) -- (5.556,2.529) -- (5.608,2.534) -- (5.660,2.538) -- (5.712,2.542) -- (5.764,2.544) -- (5.816,2.546) -- (5.868,2.547) -- (5.921,2.546) -- (5.974,2.545) -- (6.000,3.000) -- (5.000,3.000) -- cycle;
  \fill[blue!30] (6.000,2.544) -- (6.030,2.543) -- (6.060,2.541) -- (6.091,2.539) -- (6.121,2.536) -- (6.152,2.533) -- (6.182,2.530) -- (6.213,2.527) -- (6.243,2.523) -- (6.274,2.518) -- (6.305,2.514) -- (6.336,2.509) -- (6.366,2.503) -- (6.397,2.497) -- (6.428,2.491) -- (6.459,2.485) -- (6.491,2.478) -- (6.522,2.470) -- (6.553,2.462) -- (6.584,2.454) -- (6.600,2.000) -- (6.000,2.000) -- cycle;
  \draw[gray!70] (0,0) grid (8,4);
  \draw[violet, very thick] (1.4,1.55) -- (1.4,1);
  \draw[orange!85!black, line width=2.2pt] (1.4,1) -- (1,1);
  \draw[orange!85!black, line width=2.2pt] (6,2) -- (6.6,2);
  \draw[violet, very thick] (6.6,2) -- (6.6,2.45);
  \draw[black, very thick, ->] (1.4,1.55) .. controls (3.0,1.0) and (4.6,3.0) .. (6.6,2.45);
  \node[open] at (2.000,1.453) {};
  \node[open] at (3.000,1.656) {};
  \node[open] at (3.850,2.000) {};
  \node[open] at (4.000,2.064) {};
  \node[open] at (5.000,2.423) {};
  \node[open] at (6.000,2.544) {};
  \node[corner, label={[lab]above left:$A$}] at (1.4,1.55) {};
  \node[corner, label={[lab]above:$B$}] at (6.6,2.45) {};
  \node[corner, label={[lab]below left:$c_A$}] at (1,1) {};
  \node[corner, label={[lab]above left:$c_B$}] at (6,2) {};
  \node[lab] at (3.9,2.75) {$C$};
  \node[lab] at (1.5,2.35) {$\hat K_0$};
  \node[lab] at (6.5,3.35) {$\hat K_n$};
  \begin{scope}[shift={(0,-1.1)}]
    \fill[green!45] (0,0) rectangle (0.5,0.3);
    \node[lab, right] at (0.6,0.15) {$\hat R_k$, $s_k=+1$ (ccw loop)};
    \fill[blue!30] (0,-0.5) rectangle (0.5,-0.2);
    \node[lab, right] at (0.6,-0.35) {$\hat R_k$, $s_k=-1$ (cw loop)};
    \node[open] at (0.25,-0.85) {};
    \node[lab, right] at (0.6,-0.85) {crossing points $p_k$};
    \draw[orange!85!black, line width=2.2pt] (4.2,0.15) -- (4.7,0.15);
    \node[lab, right] at (4.8,0.15) {partial edge: $O(h^2)$};
    \draw[violet, very thick] (4.2,-0.35) -- (4.7,-0.35);
    \node[lab, right] at (4.8,-0.35) {coordinate line: $O(h^2)$};
  \end{scope}
\end{tikzpicture}
\caption{Cell-by-cell decomposition \eqref{eq:cells} of the error of a path $C$ from $A$ to $B$. In each end cell the end route $\Gamma_A$ resp.\ $\Gamma_B$ (a coordinate line, violet, and a partial edge, orange) contributes $O(h^2)$.
In every cell $\hat K_k$ the loop formed by $C_k$ and a boundary route (and, in the end cells, the end route) encloses a region $\hat R_k$, shown here for the route with the smaller area; its contribution is $\pm\iint_{R_k}(\rho-\rho_{h,k})=O(h^3)$,
with $+$ for a counter-clockwise (ccw, green) and $-$ for a clockwise (cw, blue) loop. The errors of the partial edges at the crossing points cancel between neighbouring cells (Lemma~\ref{lem:partial}).
Hence $E(C)=O(h^2)+N_C\,O(h^3)$.}
\label{fig:long}
\end{figure}

Figure \ref{fig:long} shows an arbitrary path between two interior points. By \eqref{eq:cells}, the error of a line integral along this path can 
be decomposed into loops of error $O(h^3)$ where the path enters and exits a cell, and end point terms of $O(h^2)$ in the start and end cells.

\begin{remark}[Order of the estimate]
Theorem~\ref{thm:long} is an upper bound. The proof shows where it can be attained: the endpoint terms are
partial-edge interpolation errors, which are $O(h^2)$ and generally nonzero, and the $N_C=O(1/h)$ cells each
contribute $O(h^3)$ with signs set by the path. We do not claim a matching lower bound for every field and path;
cancellations between these terms can make $|E(C)|$ smaller in particular cases. A cell that fails (\ref{as:scaling}), for instance because it is not a
parallelogram up to $O(h^2)$, costs $O(h^2)$ instead of $O(h^3)$ when the path crosses it. A bounded number of such cells therefore leaves the error $O(h^2)$,
whereas $O(1/h)$ of them, for instance when every cell along the path is skewed, can reduce the bound to $O(h)$.
\end{remark}

\begin{remark}[Independence of the coordinate system]\label{rem:coord}
The mesh enters the estimates only through the scaling (\ref{as:scaling}) of the pulled-back components. A lower bound on $J$ is used neither in the
estimates per cell nor through the scalar density $\hat\rho_h=\rho_h/J$ of $\zeta_h$, which never appears: the vorticity 2-forms are compared through the integrated error \eqref{eq:rhoc}. The $O(h^2)$ convergence of line integrals therefore holds even if the coordinate system is singular, for
instance on the cells of a longitude--latitude grid that touch the pole, where an edge collapses to a point and $J\to0$ (Section~\ref{sec:pole}). Pointwise quantities,
such as the zonal component of $v_h$, involve a division by $J$ and are not covered by these estimates. Moreover, what matters is the regularity of $\rho$ in \eqref{eq:pullbackzeta}, not of $\hat\rho=\rho/J$: line integrals keep their order even for a
field whose vorticity diverges at the singular point, provided (\ref{as:scaling}) holds (Section~\ref{sec:pole}).
\end{remark}

\subsection{Special cases}

\begin{corollary}[Closed paths and irrotational fields]\label{cor:closed}
Let $C$ be closed, with $A=B$. Then $E(C)=\sum_ks_k\iint_{R_k}(\rho-\rho_{h,k})$ and $|E(C)|\le \kappa\,h^2(hN_C+N_{\rm bad})$, which is $O(h^2)$ when $N_C=O(1/h)$ and $N_{\rm bad}=O(1)$. If $v$ is irrotational, $\zeta\equiv0$, then $\zeta_h\equiv0$ and
$E(C)=0$: the interpolated circulation around any closed loop vanishes exactly.
\end{corollary}
\begin{proof}
Take $c_B=c_A$ and $\Gamma_B=-\Gamma_A$ in Theorem~\ref{thm:long}; the endpoint terms cancel. For
$\zeta\equiv0$ the constant $\rho_{h,k}$ in (F2) is the mean of $\rho=0$, so $\zeta_h=0$ as well, and every term of the sum vanishes.
\end{proof}

\begin{corollary}[Gradient fields]\label{cor:gradient}
Let $v=\dd\psi$ and let $\psi_h$ be the continuous piecewise bilinear interpolant of $\psi$ at the cell corners.
Then $v_h=\dd\psi_h$ and, for every path $C$ from $A$ to $B$,
\[
  E(C)=(\psi-\psi_h)(B)-(\psi-\psi_h)(A).
\]
\end{corollary}
\begin{proof}
Let $\mathbf x_0,\dots,\mathbf x_3$ be the corners of $\hat K$ in the numbering of Fig.~\ref{fig:cell}, so that $\alpha_0=\psi(\mathbf x_1)-\psi(\mathbf x_0)$, $\alpha_2=\psi(\mathbf x_2)-\psi(\mathbf x_3)$,
and similarly for $\alpha_1,\alpha_3$. The bilinear interpolant is
$\psi_h=\sum_j\psi(\mathbf x_j)\Phi^j$ with $\Phi^0=(1-\xi^1)(1-\xi^2)$, $\Phi^1=\xi^1(1-\xi^2)$, $\Phi^2=\xi^1\xi^2$, $\Phi^3=(1-\xi^1)\xi^2$, and
$\partial_1\psi_h=(1-\xi^2)\alpha_0+\xi^2\alpha_2=v_{h,1}$, $\partial_2\psi_h=(1-\xi^1)\alpha_3+\xi^1\alpha_1=v_{h,2}$ by (F3). Hence $v_h=\dd\psi_h$, and
the claim follows from $\int_C\dd f=f(B)-f(A)$ applied to $\psi$ and to $\psi_h$.
\end{proof}

Corollary~\ref{cor:gradient} shows that for irrotational fields the line integral error is controlled entirely by the
pointwise error of bilinear interpolation at the two end points, which is $O(h^2)$ and vanishes if both end
points are grid nodes. For solenoidal fields, or in general, the vorticity terms in Theorem~\ref{thm:long} are also present, but they are bounded
as above.

\section{Numerical experiments}
\label{sec:numerics}

We test the estimates of Section~\ref{sec:error} on a curvilinear mesh with analytic fields whose line integrals are known to
round-off. 

\subsection{Set-up}
\label{sec:setup}

\paragraph{Mesh}
The mesh is the image of the uniform $N\times N$ grid on $[0,1]^2$, $h=1/N$, under the smooth distortion
\[
  (s,t)\longmapsto\bigl(s+0.1\sin2\pi s\,\sin\pi t,\;t+0.1\sin\pi s\,\sin2\pi t\bigr),
\]
with straight-edged (bilinear) cells, so that (\ref{cond:maps}) holds. The cells are strongly non-orthogonal near the corners of the unit
square. We use $N=8,16,32,64,128,256$.

\paragraph{Fields}
Two analytic fields are used.
\begin{itemize}
\item A \emph{gradient field} $v=\dd\psi$ with $\psi=\sin(2x+\tfrac12)\cos3y+\tfrac12x^2y$. Its line integral is
$\psi(B)-\psi(A)$.
\item A \emph{non-gradient field} $v=(\sin2y+x^2)\,\dd x+(\cos3x+xy)\,\dd y$ with vorticity $\zeta=\dd v=(-3\sin3x+y-2\cos2y)\,\dd x\wedge\dd y$. Its
line integral is computed by composite Gauss--Legendre quadrature, which is converged to round-off.
\end{itemize}
The edge data $\alpha_i$ are the exact line integrals along the straight cell edges, and $v_h$ is the interpolant \eqref{eq:Ih}.
$\int_Cv_h$ is evaluated by splitting $C$ at every cell crossing and integrating the pulled-back form
$v_{h,1}\,\dd\xi^1+v_{h,2}\,\dd\xi^2$ of Lemma~\ref{lem:facts}(F3) piece by piece.

\paragraph{Paths}
The \emph{open} path is a cubic B\'ezier curve from $A$ to $B$, with $A$ in cell $(N/4,N/4)$ and $B$ in cell $(3N/4,3N/4)$. The
\emph{closed} path is a cubic B\'ezier loop that starts and ends at a point $P$ in cell $(N/4,N/4)$. The end points $A$, $B$ (and $P$) are
placed at three kinds of positions, given as reference coordinates $(\xi^1,\xi^2)$ of their cell:
\begin{center}
\begin{tabular}{lccc}
\hline
 & $A$ (and $P$) & $B$ \\
\hline
vertices & $(0,0)$ & $(0,0)$\\
on edges & $(0.37,0)$ & $(0,0.62)$\\
inside cells & $(0.37,0.61)$ & $(0.62,0.28)$\\
\hline
\end{tabular}
\end{center}

\begin{figure}[ht]
\centering
\includegraphics[width=\textwidth]{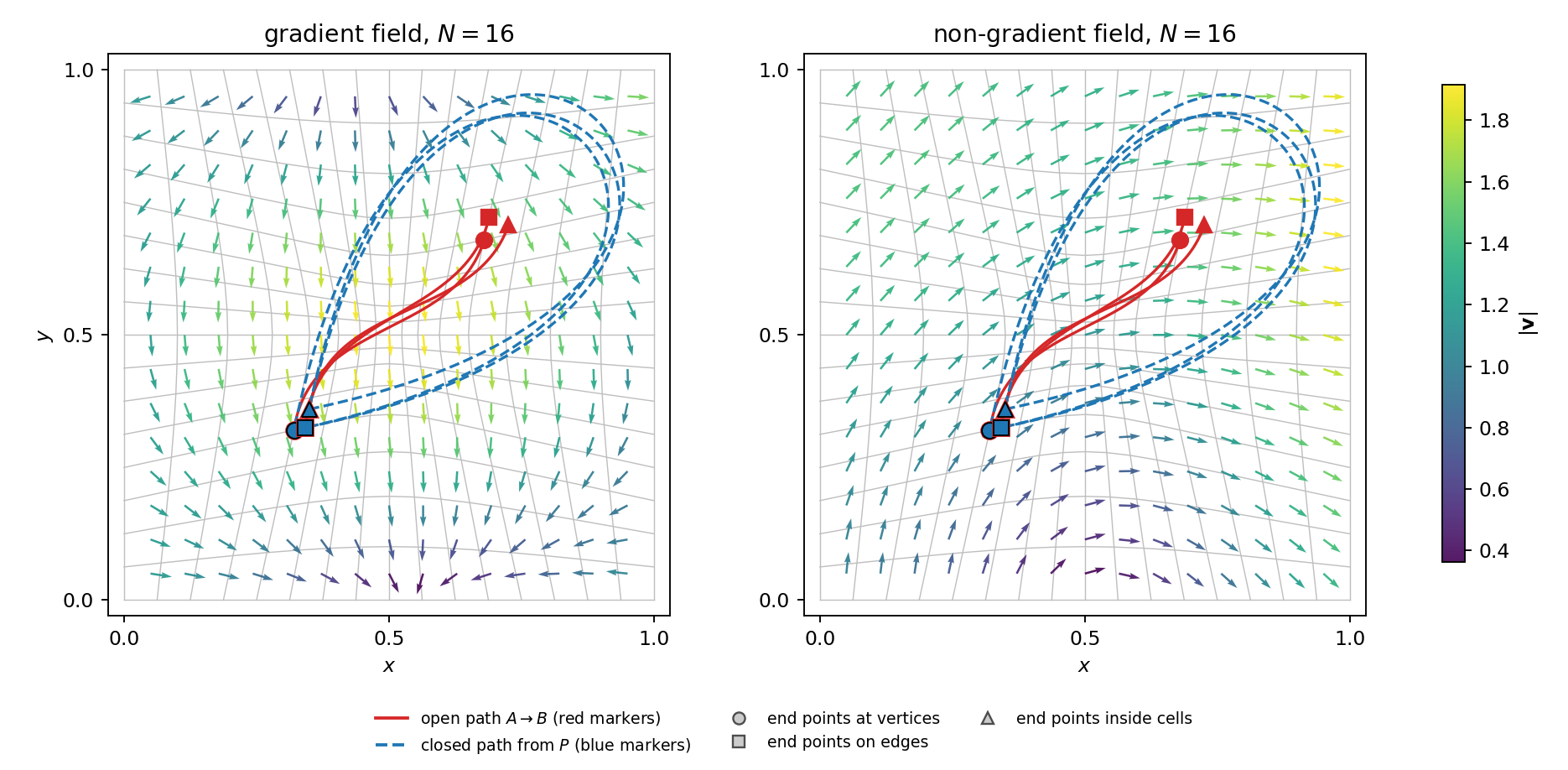}
\caption{Set-up of the numerical experiments at $N=16$: the distorted mesh (grey), the gradient field (left) and the non-gradient field (right)
drawn as unit arrows coloured by $|\mathbf v|$, the open paths $A\to B$ (red) and the closed paths (blue, dashed). Circles, squares
and triangles mark end points (start points of the closed paths) at vertices, on edges and inside cells; the paths for the three cases nearly
coincide.}
\label{fig:setup}
\end{figure}

Figure~\ref{fig:setup} shows the mesh at $N=16$, the two fields and the paths.

\subsection{Building blocks}

In the cell $(N/2,N/2)$ with the non-gradient field, we compute the three building blocks of Section~\ref{sec:error} directly
(Table~\ref{tab:blocks}). The corner-to-corner error along the reference parabola $\xi^2=(\xi^1)^2$ equals $+\iint_R(\rho-\rho_h)\,\dd\xi^1\,\dd\xi^2$
(Proposition~\ref{prop:corner}), the partial-edge error equals $F(s)-sF(1)$ (Proposition~\ref{prop:edge}), and the
edge-to-interior error equals the blend of the cropped-edge errors plus the interpolation remainder
(Proposition~\ref{prop:line}). All three identities hold to $4\times10^{-17}$ or better. The measured orders agree with the propositions:
$O(h^3)$ for the corner-to-corner and full-coordinate-line errors and for the remainder in
Proposition~\ref{prop:line}, and $O(h^2)$ for the partial edge and for the edge-to-interior error. The $O(h^3)$ rates approach $3$ from
above as $N$ grows (last row of Table~\ref{tab:blocks}).

\begin{table}[ht]
\centering
\small
\begin{tabular}{rccccc}
\hline
$N$ & corner & edge point & edge to interior & remainder & full line\\
& (Prop.~\ref{prop:corner}) & (Prop.~\ref{prop:edge}) & (Prop.~\ref{prop:line}) & (Prop.~\ref{prop:line}) & ($q^2=1$)\\
\hline
8   & $6.71\times10^{-5}$ & $3.60\times10^{-4}$ & $1.21\times10^{-4}$ & $5.67\times10^{-5}$ & $9.09\times10^{-5}$\\
16  & $5.72\times10^{-6}$ & $7.00\times10^{-5}$ & $3.12\times10^{-5}$ & $4.02\times10^{-6}$ & $6.55\times10^{-6}$\\
32  & $6.07\times10^{-7}$ & $1.62\times10^{-5}$ & $7.96\times10^{-6}$ & $2.88\times10^{-7}$ & $4.71\times10^{-7}$\\
64  & $7.10\times10^{-8}$ & $3.97\times10^{-6}$ & $2.00\times10^{-6}$ & $2.24\times10^{-8}$ & $3.68\times10^{-8}$\\
128 & $8.63\times10^{-9}$ & $9.87\times10^{-7}$ & $5.01\times10^{-7}$ & $1.96\times10^{-9}$ & $3.21\times10^{-9}$\\
256 & $1.06\times10^{-9}$ & $2.46\times10^{-7}$ & $1.25\times10^{-7}$ & $1.92\times10^{-10}$ & $3.14\times10^{-10}$\\
\hline
rate & $3.02$ & $2.00$ & $2.00$ & $3.35$ & $3.35$\\
\hline
\end{tabular}
\caption{Absolute error of the building blocks in one cell (non-gradient field): $|E|$, and the observed order $\log_2$ of the ratio of the
last two entries.}
\label{tab:blocks}
\end{table}

\subsection{Open and closed paths}
\label{sec:paths}

\begin{figure}[ht]
\centering
\includegraphics[width=\textwidth]{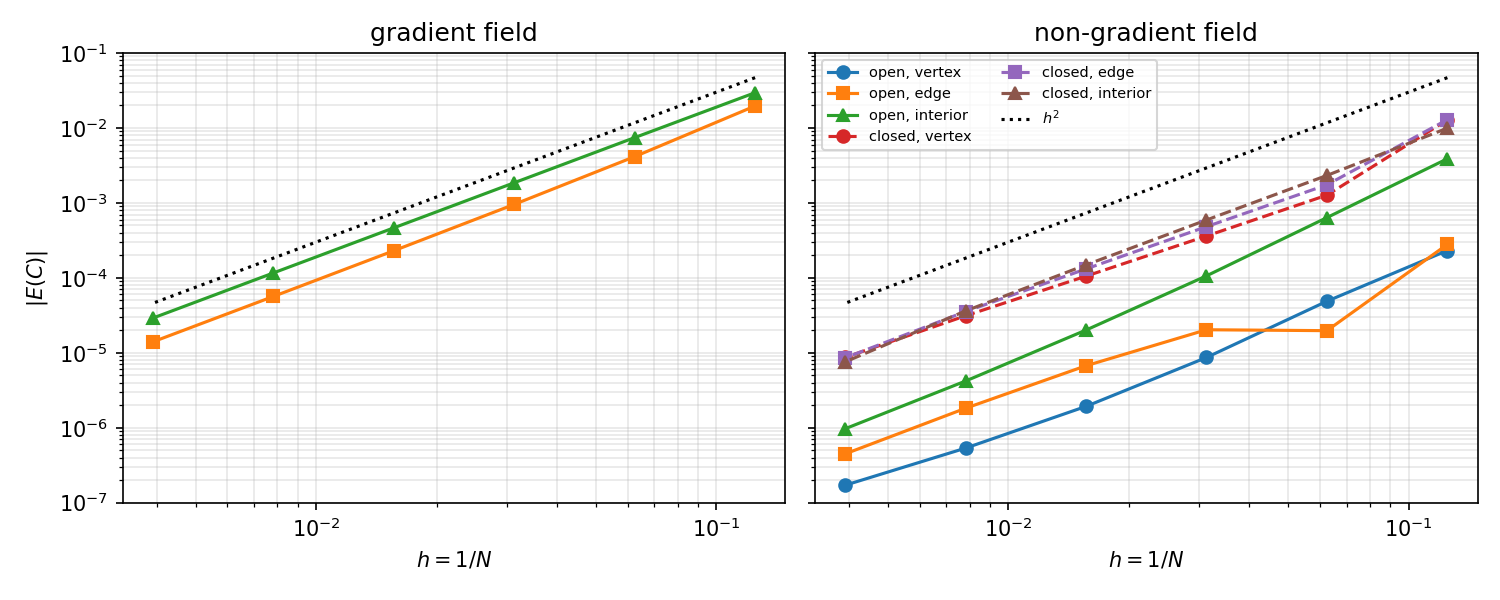}
\caption{$|E(C)|$ against $h=1/N$ for the gradient field (left) and the non-gradient field (right), for open (solid) and closed
(dashed) paths with end points at vertices, on edges and inside cells. The dotted line shows $h^2$. The errors
that are analytically zero (gradient field, closed paths and open paths between vertices) are at round-off level, $10^{-16}$--$10^{-15}$, below the range of the plot, and are not shown.}
\label{fig:conv}
\end{figure}

Table~\ref{tab:paths} and Fig.~\ref{fig:conv} show the error $|E(C)|$ for the open and the closed path.

\begin{table}[ht]
\centering
\scriptsize
\setlength{\tabcolsep}{3pt}
\resizebox{\textwidth}{!}{%
\begin{tabular}{llrrrrrrr}
\hline
field & path, end points & $N=8$ & $16$ & $32$ & $64$ & $128$ & $256$ & order\\
\hline
gradient & open, vertices & \multicolumn{6}{c}{$\le1.5\times10^{-12}$ (round-off)} & --\\
gradient & open, edges & $1.96\times10^{-2}$ & $4.14\times10^{-3}$ & $9.55\times10^{-4}$ & $2.30\times10^{-4}$ & $5.64\times10^{-5}$ & $1.40\times10^{-5}$ & $2.08\pm0.06$\\
gradient & open, inside & $2.95\times10^{-2}$ & $7.43\times10^{-3}$ & $1.86\times10^{-3}$ & $4.64\times10^{-4}$ & $1.16\times10^{-4}$ & $2.90\times10^{-5}$ & $2.00\pm0.00$\\
gradient & closed, any & \multicolumn{6}{c}{$\le5.7\times10^{-12}$ (round-off)} & --\\
\hline
non-grad. & open, vertices & $2.31\times10^{-4}$ & $4.87\times10^{-5}$ & $8.66\times10^{-6}$ & $1.93\times10^{-6}$ & $5.35\times10^{-7}$ & $1.71\times10^{-7}$ & $2.11\pm0.21$\\
non-grad. & open, edges & $2.80\times10^{-4}$ & $1.97\times10^{-5}$ & $2.03\times10^{-5}$ & $6.72\times10^{-6}$ & $1.82\times10^{-6}$ & $4.48\times10^{-7}$ & $1.67\pm0.56$\\
non-grad. & open, inside & $3.88\times10^{-3}$ & $6.37\times10^{-4}$ & $1.06\times10^{-4}$ & $2.01\times10^{-5}$ & $4.20\times10^{-6}$ & $9.69\times10^{-7}$ & $2.40\pm0.14$\\
non-grad. & closed, vertex & $1.28\times10^{-2}$ & $1.27\times10^{-3}$ & $3.61\times10^{-4}$ & $1.05\times10^{-4}$ & $3.12\times10^{-5}$ & $8.66\times10^{-6}$ & $2.01\pm0.35$\\
non-grad. & closed, edge & $1.29\times10^{-2}$ & $1.74\times10^{-3}$ & $4.82\times10^{-4}$ & $1.32\times10^{-4}$ & $3.55\times10^{-5}$ & $8.56\times10^{-6}$ & $2.04\pm0.22$\\
non-grad. & closed, inside & $9.95\times10^{-3}$ & $2.32\times10^{-3}$ & $5.92\times10^{-4}$ & $1.49\times10^{-4}$ & $3.62\times10^{-5}$ & $7.56\times10^{-6}$ & $2.05\pm0.06$\\
\hline
\end{tabular}}
\caption{Absolute error $|E(C)|$ of the line integral of the mimetic interpolant. ``order'' is the slope of a least-squares fit of $\log|E|$ against $\log h$ over $N=8,\dots,256$, with the half-width of its $95\%$ interval from Student's $t$ distribution with four degrees of freedom. The interval measures how well a power law fits; it is not a confidence statement, because the deviations are systematic (end-point cancellations).}
\label{tab:paths}
\end{table}

The results are consistent with Theorem~\ref{thm:long} and its corollaries.
\begin{enumerate}
\item \emph{Second order or better.} For all eight cases with a non-zero error, $|E(C)|/h^2$ stays bounded (by $1.9$ for the gradient field and by $0.83$ for the
non-gradient field), and the fitted orders lie between $1.7$ and $2.4$. The closed paths and the gradient-field paths give orders between $2.0$ and $2.1$. Order $2$ lies within the $95\%$ interval of every case except
the gradient-field path between edge points ($2.08\pm0.06$) and the non-gradient path with end points inside cells ($2.40\pm0.14$), which converge slightly faster, as the upper bound allows. The open paths
of the non-gradient field have very small errors ($|E|/h^2\le0.25$, and $\le0.03$ between vertices and between edge points) and irregular rates: for the edge-point path, $|E|$ does not decrease between $N=16$ and
$N=32$, which lowers its fitted order to $1.67$ and widens its interval to $\pm0.56$, because the endpoint term changes sign between $N=8$ and $N=16$ (see below). These
fluctuations do not contradict the bound $|E|\le \kappa\,h^2$, which only requires $|E|/h^2$ to stay bounded, but the fitted orders of these paths should not be read as convergence rates.
\item \emph{Closed paths and gradient fields} (Corollaries~\ref{cor:closed} and~\ref{cor:gradient}). For the gradient field,
$E=0$ for every closed path, whatever the position of its start point, and for the open path between vertices. The computed values are
below $5.8\times10^{-12}$, which is round-off: the reference-space velocities scale like $N$, so the round-off grows like $1/h$.
For the other open paths, the identity
$E=(\psi-\psi_h)(B)-(\psi-\psi_h)(A)$ holds to $1.5\times10^{-12}$, so the error equals the difference of the bilinear interpolation errors at the end points and is
$O(h^2)$.
\item \emph{Decomposition} (Theorem~\ref{thm:long}). For the non-gradient field we computed independently (i) the endpoint terms
$E(\Gamma_A)+E(\Gamma_B)$ of \eqref{eq:cells}, and (ii) the vorticity term $\sum_ks_k\iint_{R_k}(\rho-\rho_{h,k})$. For (ii), the script
follows the proof of the theorem cell by cell. Every visit of a cell by $C$ is closed by the route along the cell boundary that encloses the smaller area (and, in the first and last cells, by $\Gamma_A$ and $\Gamma_B$), which gives the loop $L_k$. The script then integrates $\rho-\rho_{h,k}$ over the region enclosed by $L_k$, with sign $s_k$, on a fine grid of points of the reference square. Their sum
reproduces $E(C)$ with a residual of at most $0.7\%$ of the sum of the term magnitudes at $N=64$ (Table~\ref{tab:decomp}); the
residual is the sampling error of the regions $R_k$. The vorticity terms of the largest single cell scale like $h^{2.5}$--$h^{2.9}$ on the three finest grids, approaching the $O(h^3)$ per cell of Lemma~\ref{lem:facts}(F2), and the endpoint terms are $O(h^2)$ and vanish when the path starts
and ends at vertices or is closed.
\end{enumerate}

\begin{table}[ht]
\centering
\small
\begin{tabular}{llrrrr}
\hline
path & end points & $E(C)$ & $E(\Gamma_A)+E(\Gamma_B)$ & vorticity term & residual\\
\hline
open & vertices & $\phantom{-}1.93\times10^{-6}$ & $0$ & $\phantom{-}1.87\times10^{-6}$ & $\phantom{-}5.4\times10^{-8}$\\
open & edges & $\phantom{-}6.72\times10^{-6}$ & $\phantom{-}3.00\times10^{-6}$ & $\phantom{-}3.73\times10^{-6}$ & $-1.2\times10^{-8}$\\
open & inside & $-2.01\times10^{-5}$ & $-2.31\times10^{-5}$ & $\phantom{-}3.00\times10^{-6}$ & $-1.6\times10^{-8}$\\
closed & vertex & $-1.05\times10^{-4}$ & $0$ & $-1.05\times10^{-4}$ & $\phantom{-}5.0\times10^{-8}$\\
closed & edge & $-1.32\times10^{-4}$ & $0$ & $-1.32\times10^{-4}$ & $\phantom{-}2.1\times10^{-7}$\\
closed & inside & $-1.49\times10^{-4}$ & $0$ & $-1.49\times10^{-4}$ & $\phantom{-}1.8\times10^{-9}$\\
\hline
\end{tabular}
\caption{Decomposition of the error of Theorem~\ref{thm:long} for the non-gradient field at $N=64$. The residual is
$E(C)-[E(\Gamma_A)+E(\Gamma_B)]-[\text{vorticity term}]$.}
\label{tab:decomp}
\end{table}

\begin{remark}
The open paths of the non-gradient field show that the theorem is an upper bound. For the path with end points inside cells, the endpoint terms ($-2.3\times10^{-5}$ at $N=64$)
dominate the vorticity term ($+3.0\times10^{-6}$), so $E(C)$ behaves like the pointwise interpolation error at the end points, which has no reason to be monotone in $N$. For the path between edge points,
the endpoint term changes sign between $N=8$ ($-2.0\times10^{-4}$) and $N=16$ ($+4.2\times10^{-6}$), and $|E|$ is therefore much smaller than $\kappa\,h^2$ at $N=16$. These are properties of the particular end
points and path, not general rates.
\end{remark}

\subsection{A mesh with a crease}
\label{sec:crease}

\begin{figure}[ht]
\centering
\includegraphics[width=0.85\textwidth]{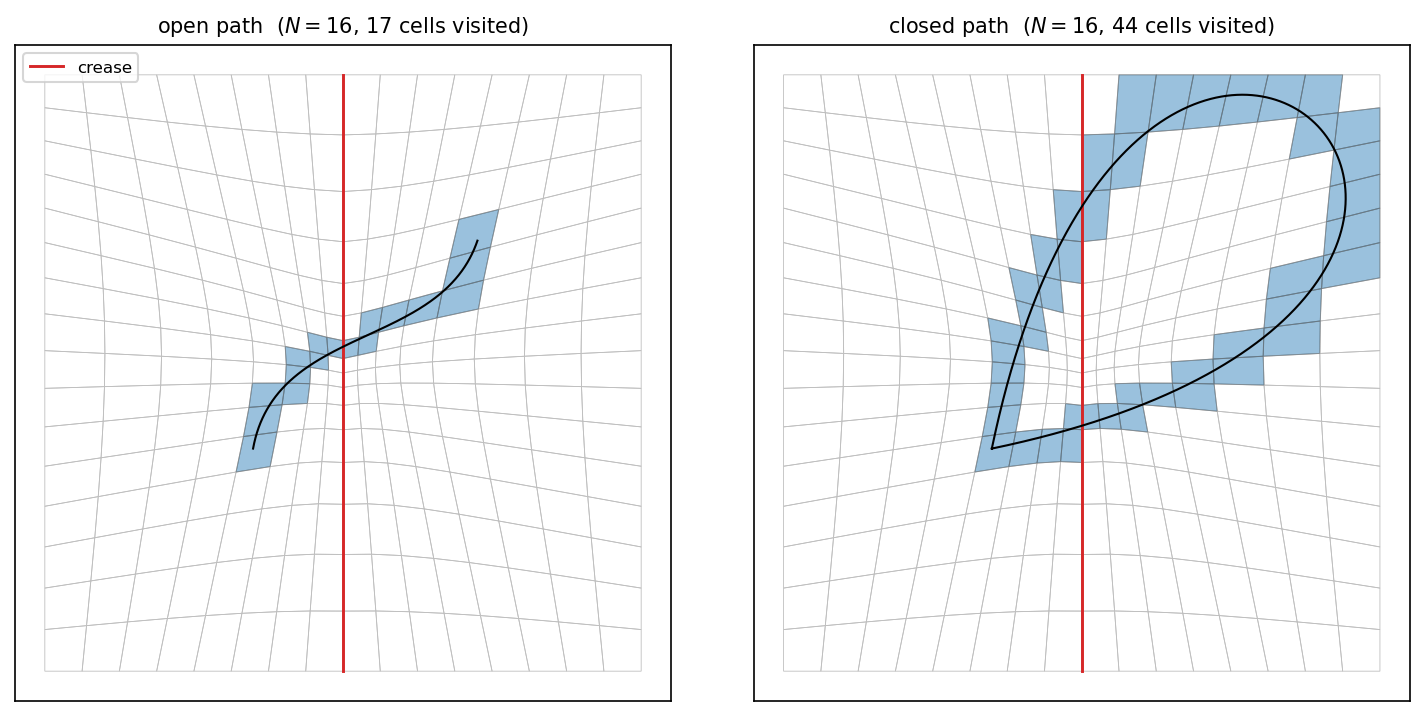}
\caption{The mesh with a crease along $x\approx\frac12$ (red), with $N=16$: the open path (left) and the closed path (right) with end points inside cells. The cells visited by each path are shaded. The mesh is continuous
across the crease, but the grid lines that cross it are bent.}
\label{fig:creasemeshes}
\end{figure}

Assumption (\ref{as:scaling}) constrains each cell separately, and nothing in the proofs compares a cell with its neighbours. To check that paths
may cross a line where the mesh is only continuous, as on a panel edge of a cubed-sphere grid, we repeat the experiments on a mesh whose
grid lines are bent along $x\approx\frac12$. The vertices are those of Section~\ref{sec:setup} with the additional shift
$y\mapsto y+0.075\,|s-\tfrac12|\sin\pi t$, which leaves the mesh continuous but makes the slope of the grid lines jump
by up to $0.15$ rad across $s=\frac12$. Both the open path from $A$ to $B$ and the closed loops cross the crease (Figure~\ref{fig:creasemeshes}). The results are in
Table~\ref{tab:crease}. The behaviour is that of the smooth mesh (Table~\ref{tab:paths}): the closed paths converge at orders $2.00$ to $2.05$, the open path with end points inside cells at order $2.40$, and every
closed path of the gradient field gives zero to round-off ($\le5.8\times10^{-12}$), so that the tangential continuity of the interpolant across the crease is preserved. The open paths between vertices and between edge points have
very small errors ($|E|/h^2\le0.02$) and irregular rates (fitted orders $1.80\pm0.64$ and $1.70\pm0.67$, both intervals containing $2$), as on the smooth mesh.

\begin{table}[ht]
\centering
\scriptsize
\setlength{\tabcolsep}{3pt}
\resizebox{\textwidth}{!}{%
\begin{tabular}{llrrrrrrr}
\hline
field & path, end points & $N=8$ & $16$ & $32$ & $64$ & $128$ & $256$ & order\\
\hline
gradient & closed, any & \multicolumn{6}{c}{$\le5.8\times10^{-12}$ (round-off)} & --\\
\hline
non-grad. & open, vertices & $6.23\times10^{-5}$ & $3.65\times10^{-6}$ & $4.05\times10^{-6}$ & $1.30\times10^{-6}$ & $3.11\times10^{-7}$ & $5.49\times10^{-8}$ & $1.80\pm0.64$\\
non-grad. & open, edges & $2.89\times10^{-4}$ & $1.37\times10^{-5}$ & $1.61\times10^{-5}$ & $5.43\times10^{-6}$ & $1.47\times10^{-6}$ & $3.66\times10^{-7}$ & $1.70\pm0.67$\\
non-grad. & open, inside & $3.71\times10^{-3}$ & $6.02\times10^{-4}$ & $1.01\times10^{-4}$ & $1.91\times10^{-5}$ & $3.97\times10^{-6}$ & $9.04\times10^{-7}$ & $2.40\pm0.13$\\
non-grad. & closed, vertex & $1.26\times10^{-2}$ & $1.28\times10^{-3}$ & $4.13\times10^{-4}$ & $1.25\times10^{-4}$ & $3.24\times10^{-5}$ & $8.68\times10^{-6}$ & $2.00\pm0.32$\\
non-grad. & closed, edge & $1.25\times10^{-2}$ & $1.80\times10^{-3}$ & $5.42\times10^{-4}$ & $1.50\times10^{-4}$ & $3.56\times10^{-5}$ & $8.07\times10^{-6}$ & $2.05\pm0.18$\\
non-grad. & closed, inside & $9.42\times10^{-3}$ & $2.54\times10^{-3}$ & $6.24\times10^{-4}$ & $1.41\times10^{-4}$ & $3.79\times10^{-5}$ & $7.75\times10^{-6}$ & $2.05\pm0.07$\\
\hline
\end{tabular}}
\caption{As Table~\ref{tab:paths}, on the mesh with a crease along $x\approx\frac12$.}
\label{tab:crease}
\end{table}

\subsection{A singular coordinate system: a pole}
\label{sec:pole}

\begin{figure}[ht]
\centering
\includegraphics[width=0.9\textwidth]{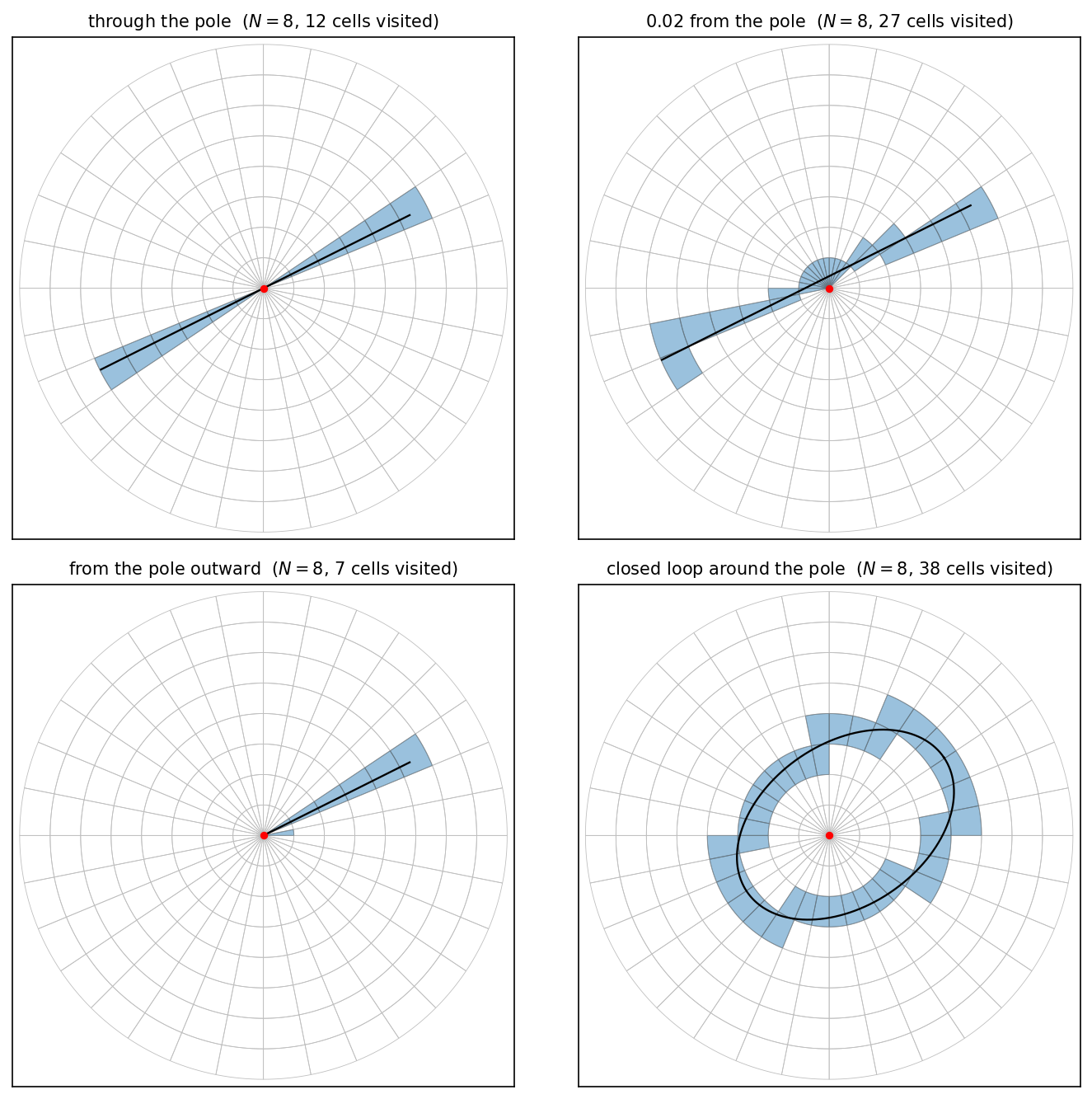}
\caption{The polar mesh with $N=8$ radial and $32$ azimuthal cells, and the four paths of this section: the straight line through the centre (the pole, in red), the parallel line at distance $0.02$, the
line starting at the pole, and the closed loop around it. The cells visited by each path are shaded. All the cells that touch the pole have a collapsed edge there.}
\label{fig:polemeshes}
\end{figure}

The estimates of Section~\ref{sec:error} use the mesh only through (\ref{as:scaling}) and do not need $J$ to be bounded below. To test this, we use a mesh with a
singularity: the planar analogue of the pole of a longitude--latitude grid. The cells are the images of $[0,1]^2$ under
$(s,t)\mapsto c+R\,s\,(\cos2\pi t,\sin2\pi t)$ with $c=(0.5,0.5)$, $R=0.45$, and there are $N$ radial and $4N$ azimuthal cells. The edges are radial
segments and circular arcs, and the interpolant is defined by pull-back to the reference square as before, with exact edge integrals. The $4N$ cells
that touch the centre have a collapsed edge, so their Jacobian $J=2\pi R^2\,s\,\Delta s\,\Delta t$ tends to zero at the centre, and no lower bound
$J\ge M^{-1}h^2$ holds. At every resolution the polar cells differ from parallelograms by $O(h^2)$, i.e.\ they satisfy \eqref{eq:parallelogram}, including the cells at the pole, so (\ref{cond:maps}) holds although they degenerate to triangles there. The field is smooth in the plane, so (\ref{as:scaling}) holds. We integrate along four paths: a straight line through the centre
with both end points inside cells, a parallel line at distance $0.02$ from it, a straight line starting at the centre, and a closed loop (an ellipse with semi-axes $0.22$ and $0.15$)
around the centre (Figure~\ref{fig:polemeshes}).

\begin{table}[ht]
\centering
\scriptsize
\setlength{\tabcolsep}{3pt}
\resizebox{\textwidth}{!}{%
\begin{tabular}{llrrrrrrr}
\hline
field & path, end points & $N=8$ & $16$ & $32$ & $64$ & $128$ & $256$ & order\\
\hline
non-grad. & through the pole & $2.86\times10^{-3}$ & $6.43\times10^{-4}$ & $1.97\times10^{-4}$ & $2.21\times10^{-5}$ & $9.30\times10^{-6}$ & $3.17\times10^{-6}$ & $2.02\pm0.33$\\
non-grad. & $0.02$ from the pole & $2.04\times10^{-3}$ & $1.58\times10^{-4}$ & $6.28\times10^{-5}$ & $1.47\times10^{-5}$ & $3.98\times10^{-6}$ & $5.57\times10^{-7}$ & $2.21\pm0.39$\\
non-grad. & from the pole outward & $9.01\times10^{-4}$ & $2.13\times10^{-4}$ & $6.26\times10^{-5}$ & $7.13\times10^{-6}$ & $3.07\times10^{-6}$ & $1.06\times10^{-6}$ & $2.00\pm0.33$\\
non-grad. & closed, around the pole & $4.62\times10^{-3}$ & $1.27\times10^{-3}$ & $2.97\times10^{-4}$ & $6.55\times10^{-5}$ & $1.78\times10^{-5}$ & $4.56\times10^{-6}$ & $2.02\pm0.06$\\
gradient & through the pole & $3.11\times10^{-3}$ & $6.72\times10^{-4}$ & $2.36\times10^{-4}$ & $3.50\times10^{-5}$ & $1.24\times10^{-5}$ & $3.48\times10^{-6}$ & $1.97\pm0.20$\\
gradient & closed, around the pole & \multicolumn{6}{c}{$\le1.2\times10^{-12}$ (round-off)} & --\\
\hline
\end{tabular}}
\caption{As Table~\ref{tab:paths}, on the polar mesh whose centre is a singular point of the coordinate system.}
\label{tab:pole}
\end{table}

Table~\ref{tab:pole} shows that all paths, including the one through the singular point and the one that starts there, converge at fitted order
$2.0$ to $2.2$ (the interval of every path contains $2$), with $|E|/h^2\le0.33$. The rates between consecutive grids are noisy ($1.2$ to $3.7$) because the end points move relative to
their cells as $N$ changes. For the gradient field, every closed path still gives $E=0$ to round-off. A singular coordinate system therefore
delivers the same second-order convergence of line integrals as a regular one, in agreement with Remark~\ref{rem:coord}.

\paragraph{A field that is singular at the pole}
The field above is smooth in the plane, so its vorticity is bounded. A more demanding test is a field whose \emph{polar} components are smooth, which is the planar
analogue of a field with smooth longitude--latitude components $(u,v)$ at a pole: $v=v_r\,\dd r+r\,v_\theta\,\dd\theta$ with $v_r=0.4\cos\theta$ and
$v_\theta=1+0.5\sin\theta$. Its direction at the centre depends on $\theta$, and its vorticity $\hat\rho=(1+0.9\sin\theta)/r$ diverges like $1/r$, so (\ref{cond:field}) fails. The
density $\rho$, however, remains bounded and smooth in $(s,t)$, and so do the covariant components $u_1,u_2$, so (\ref{as:scaling}) holds. Table~\ref{tab:polesing} shows that, from $N=8$ to
$N=256$, $\hat\rho$ at the centre of the innermost cells grows by a factor $32$, whereas the circulation of a cell divided by its reference area $\Delta s\,\Delta t$, which equals the cell mean of $\rho$,
stays at $2\pi R\cdot1.9=5.372$. The line integrals nevertheless converge at order $1.96$ to $2.04$ on all four paths of the previous experiment
(Table~\ref{tab:polesing}; every interval contains $2$), with $|E|/h^2\le0.07$. Mimetic interpolation of line integrals is therefore insensitive to the singularity of the coordinate system and to the
divergent behaviour of $\hat\rho$, as long as $\rho$ and the covariant components remain regular, as stated in Remark~\ref{rem:coord}.

\begin{table}[ht]
\centering
\scriptsize
\setlength{\tabcolsep}{3pt}
\resizebox{\textwidth}{!}{%
\begin{tabular}{lrrrrrrr}
\hline
 & $N=8$ & $16$ & $32$ & $64$ & $128$ & $256$ & order\\
\hline
$\hat\rho$ at innermost cell centre & $67.6$ & $135.1$ & $270.2$ & $540.4$ & $1080.9$ & $2161.8$ & --\\
max cell mean of $\rho$ & $5.356$ & $5.368$ & $5.371$ & $5.372$ & $5.372$ & $5.372$ & --\\
$|E|$, through the pole & $1.00\times10^{-3}$ & $2.22\times10^{-4}$ & $6.78\times10^{-5}$ & $6.71\times10^{-6}$ & $2.94\times10^{-6}$ & $1.06\times10^{-6}$ & $2.04\pm0.37$\\
$|E|$, $0.02$ from the pole & $5.24\times10^{-4}$ & $1.34\times10^{-4}$ & $2.71\times10^{-5}$ & $2.07\times10^{-6}$ & $3.75\times10^{-6}$ & $5.60\times10^{-7}$ & $1.96\pm0.70$\\
$|E|$, from the pole outward & $4.76\times10^{-4}$ & $1.05\times10^{-4}$ & $3.21\times10^{-5}$ & $3.18\times10^{-6}$ & $1.39\times10^{-6}$ & $5.00\times10^{-7}$ & $2.04\pm0.37$\\
$|E|$, closed, around the pole & $1.46\times10^{-4}$ & $3.65\times10^{-5}$ & $9.13\times10^{-6}$ & $2.28\times10^{-6}$ & $5.71\times10^{-7}$ & $1.43\times10^{-7}$ & $2.00\pm0.00$\\
\hline
\end{tabular}}
\caption{Polar mesh with a field whose vorticity diverges at the centre: $\hat\rho$ grows like $N$ while the cell means of $\rho$ stay bounded, and the line-integral error keeps order two.}
\label{tab:polesing}
\end{table}

\subsection{The cubed sphere}
\label{sec:cubed}

The last experiment uses the grid for which the analysis is mainly intended: a gnomonic cubed-sphere mesh on the unit sphere, with $N\times N$ cells on each of
its six panels. We will work with the widely used equiangular mapping ~\cite{Ronchi-et-al1996,Nair-Thomas-Loft2005}, where panel $f$ is parametrised by the face angles $(\alpha,\beta)\in[-\pi/4,\pi/4]^2$ through
$\mathbf x=(\mathbf n_f+\tan\alpha\,\mathbf e_u+\tan\beta\,\mathbf e_v)/|\cdot|$. Here $\mathbf n_f$ is the unit vector normal to the face $f$ of the circumscribed cube, pointing outwards (it goes from the centre of the sphere to the centre of the panel),
and $\mathbf e_u,\mathbf e_v$ are orthogonal unit vectors tangent to that face, along its sides, with $\mathbf e_u\times\mathbf e_v=\mathbf n_f$. Cell $(i,j)$ is the image of $K$ under $\alpha=\alpha_i+\xi^1\,\pi/2N$,
$\beta=\beta_j+\xi^2\,\pi/2N$, where $\alpha_i=-\pi/4+i\pi/2N$ and $\beta_j=-\pi/4+j\pi/2N$ are the face angles of the corner of the cell with the smallest angles. The cell edges are great-circle arcs, the cells are not bilinear, the mesh is only continuous across panel edges, and three cells meet at each of the
eight cube corners. The cell maps are smooth maps of a uniform grid, so (\ref{cond:maps}) holds on every cell, with a constant independent of $N$; in particular the cells are parallelograms up to $O(h^2)$, as in \eqref{eq:parallelogram}. The same reasoning holds for other 
gnomonic cubed-sphere mappings, such as the equidistant grid and FV3's equi-edge grid, as these differ only in their choice of smooth 
mapping function~\cite{andrews2026stability,chen2021lmars}, so this just changes the constant associated with (\ref{cond:maps}). 

\begin{figure}[ht]
\centering
\includegraphics[width=\textwidth]{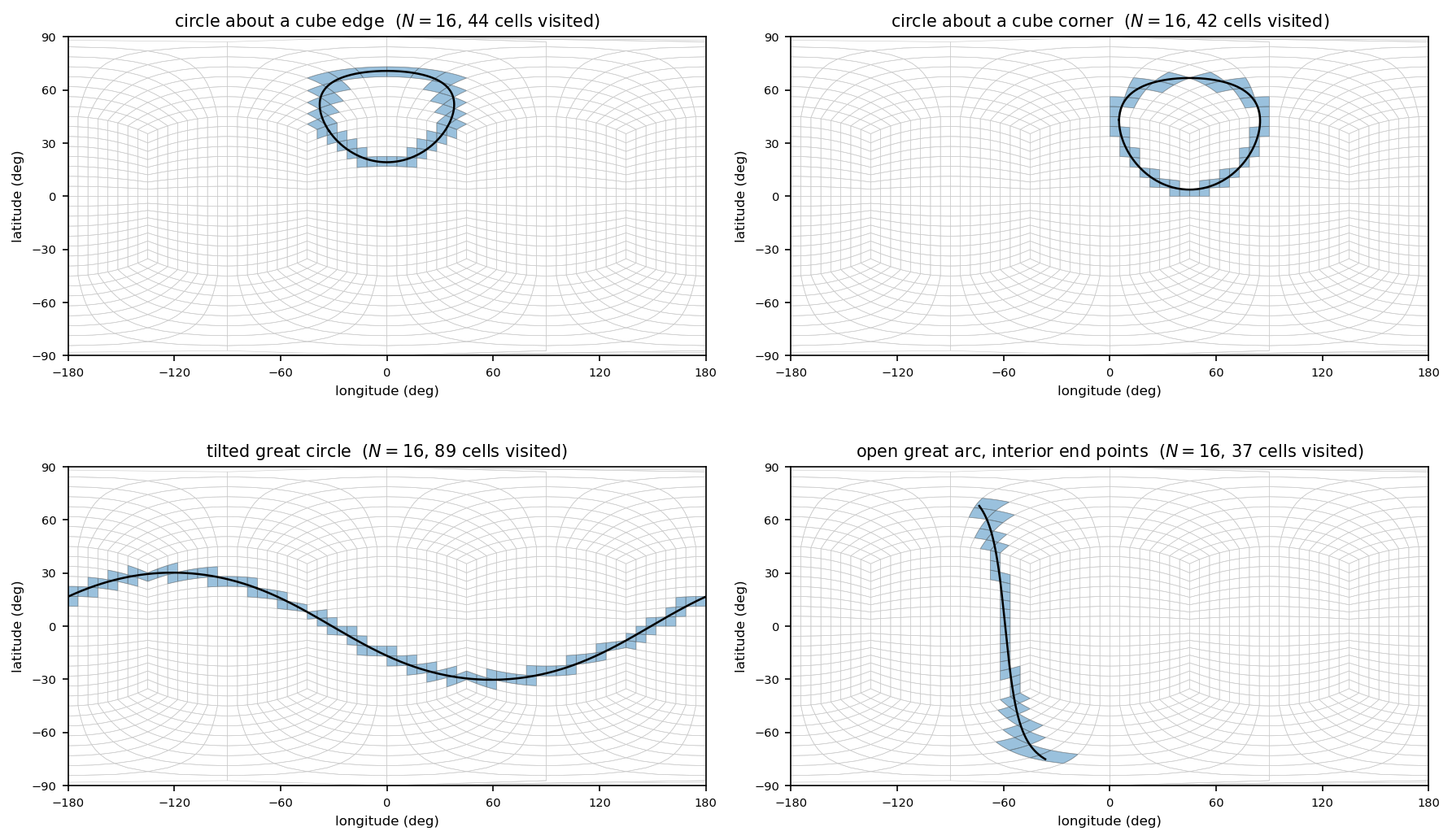}
\caption{Four of the paths of this section on the cubed sphere with $N=16$, in longitude--latitude coordinates (the cell edges are great-circle arcs, which is why the polar panels look stretched): the closed circle about a cube edge (two panels), the closed circle about a cube corner (three panels), the closed tilted great circle (four panels) and the open great-circle arc with end points inside cells that visits three panels. The cells visited by each path are shaded.}
\label{fig:cubedmeshes}
\end{figure}

The edge data are the exact integrals of
$v$ along the great-circle edges, and the interpolated line integral is computed by pulling the path back to each cell it visits.
The fields are the restrictions to the sphere of two smooth fields on $\mathrm{I\!R}^3$, a gradient field and a field with non-zero vorticity.
Seven paths are used (Figure~\ref{fig:cubedmeshes}), every one of which crosses at least one panel edge: four open great-circle arcs with end points at vertices, on edges and inside cells, the last
one visiting three panels, and three closed paths, namely small circles about the midpoint of a cube edge (two panels) and about a cube corner (three panels), and a tilted great circle that visits four panels.

\begin{table}[ht]
\centering
\scriptsize
\setlength{\tabcolsep}{3pt}
\resizebox{\textwidth}{!}{%
\begin{tabular}{llrrrrrrr}
\hline
field & path, end points & $N=8$ & $16$ & $32$ & $64$ & $128$ & $256$ & order\\
\hline
non-grad. & open, vertices & $2.23\times10^{-2}$ & $6.05\times10^{-3}$ & $1.44\times10^{-3}$ & $3.57\times10^{-4}$ & $8.93\times10^{-5}$ & $2.24\times10^{-5}$ & $2.00\pm0.03$\\
non-grad. & open, edge points & $1.90\times10^{-3}$ & $6.97\times10^{-4}$ & $1.98\times10^{-4}$ & $7.37\times10^{-5}$ & $7.83\times10^{-6}$ & $4.28\times10^{-6}$ & $1.85\pm0.35$\\
non-grad. & open, interior points & $1.20\times10^{-2}$ & $3.10\times10^{-3}$ & $5.56\times10^{-4}$ & $2.20\times10^{-4}$ & $1.04\times10^{-5}$ & $3.10\times10^{-6}$ & $2.45\pm0.49$\\
non-grad. & open, three panels & $1.64\times10^{-2}$ & $3.93\times10^{-3}$ & $1.10\times10^{-3}$ & $2.32\times10^{-4}$ & $6.52\times10^{-5}$ & $1.63\times10^{-5}$ & $2.00\pm0.06$\\
non-grad. & closed, about a cube edge & $2.01\times10^{-2}$ & $5.55\times10^{-3}$ & $1.20\times10^{-3}$ & $3.20\times10^{-4}$ & $8.30\times10^{-5}$ & $2.01\times10^{-5}$ & $2.00\pm0.05$\\
non-grad. & closed, about a cube corner & $2.05\times10^{-3}$ & $7.74\times10^{-4}$ & $1.79\times10^{-4}$ & $4.04\times10^{-5}$ & $9.37\times10^{-6}$ & $2.63\times10^{-6}$ & $1.98\pm0.15$\\
non-grad. & closed, tilted great circle & $3.04\times10^{-2}$ & $7.68\times10^{-3}$ & $1.92\times10^{-3}$ & $4.78\times10^{-4}$ & $1.19\times10^{-4}$ & $2.99\times10^{-5}$ & $2.00\pm0.00$\\
gradient & open, vertices & \multicolumn{6}{c}{$\le1.1\times10^{-11}$ (round-off)} & --\\
gradient & open, edge points & $3.49\times10^{-3}$ & $1.05\times10^{-3}$ & $1.80\times10^{-4}$ & $6.47\times10^{-5}$ & $9.35\times10^{-6}$ & $3.71\times10^{-6}$ & $2.04\pm0.23$\\
gradient & open, interior points & $1.95\times10^{-2}$ & $4.74\times10^{-3}$ & $1.27\times10^{-3}$ & $3.11\times10^{-4}$ & $2.47\times10^{-5}$ & $9.32\times10^{-6}$ & $2.28\pm0.36$\\
gradient & open, three panels & $2.32\times10^{-2}$ & $8.32\times10^{-3}$ & $1.82\times10^{-3}$ & $7.01\times10^{-4}$ & $1.09\times10^{-4}$ & $4.07\times10^{-5}$ & $1.88\pm0.21$\\
gradient & closed (all three) & \multicolumn{6}{c}{$\le1.4\times10^{-11}$ (round-off)} & --\\
\hline
\end{tabular}}
\caption{Line-integral error $|E|$ on the cubed sphere ($h=1/N$); every path crosses at least one panel edge. The order is as in Table~\ref{tab:paths}.}
\label{tab:cubed}
\end{table}

Table~\ref{tab:cubed} shows that all paths converge at fitted order $1.85$ to $2.45$, with $|E|/h^2$ bounded between $0.2$ and $2.9$ and no systematic growth, whether
the path crosses a panel edge in the middle of a cell side, passes close to a cube corner, or encircles it. For the gradient field, the closed paths give $E=0$ and the
path between vertices gives $E=0$ to round-off, as predicted by the corollaries; the former also confirms that the tangential trace of $v_h$ is continuous across the panel edges. The rates
between consecutive grids are noisy for end points on edges and in cells (between $0.9$ and $4.4$), because the end points move relative to their cells as $N$ changes.
Panel edges and cube corners therefore cost nothing in order, in agreement with the cell-by-cell character of the estimates (Section~\ref{sec:crease}).

\section{Conclusions}
\label{sec:conclusions}
The main result of this paper is that the line integrals of a lowest-order mimetically interpolated vector field converge quadratically with the mesh size: $|E(C)|\le \kappa\,h^2$ for the error
$E(C)$ of \eqref{eq:E} along a path $C$. This was not obvious from the outset. The lowest-order interpolant is only first-order accurate pointwise, and its tangential component along a cell edge is
constant, being fixed by the single edge datum (Lemma~\ref{lem:facts}), i.e.\ $v_h$ is piecewise constant along the edges of the mesh. One would therefore expect
a line integral along a path of fixed length, which crosses $O(1/h)$ cells, to be only first-order accurate, since an $O(h)$ pointwise error integrated along a path of length $O(1)$ gives an $O(h)$ error. It is not. The errors of the cells do add up along the path, but the interpolant reproduces the exact circulation along every edge, so that each visited cell contributes only $O(h^3)$ instead of the $O(h^2)$ expected from the pointwise error, and the sum over $O(1/h)$ cells is too small to spoil the order. What remains is $O(h^2)$, as proved in Theorem~\ref{thm:long} and confirmed by the experiments of Section~\ref{sec:numerics}.

More precisely, we have estimated the error $E(C)$ of the line integral of a mimetically interpolated D-grid vector field along a path $C$
that crosses many cells of a mesh of quadrilaterals. Theorem~\ref{thm:long} writes $E(C)$ exactly as the sum of two end-point terms, which are $O(h^2)$
and vanish when the path starts and ends at vertices, and one vorticity term for each visited cell, each of which is $O(h^3)$. For a path that crosses
$N_C=O(1/h)$ cells this gives the bound \eqref{eq:long-bound}, that is, second-order convergence, provided that the scaling condition
(\ref{as:scaling}) holds on all but a bounded number $N_{\rm bad}$ of the visited cells. Two special cases are exact. The error of a closed path is made of the vorticity terms only, so that
the interpolated circulation of an irrotational field around any closed loop vanishes (Corollary~\ref{cor:closed}). For a gradient field $v=\dd\psi$ the error is the difference of the bilinear interpolation errors of $\psi$ at the two end
points (Corollary~\ref{cor:gradient}), and is zero between grid nodes.

The analysis points to four situations in which second-order convergence can be lost. The first is a path that crosses many cells that are far from parallelograms, for instance strongly skewed cells.
Each such cell adds an error that is one order larger than the error of a well-shaped cell, so if this happens along the whole path, the convergence can drop to first order. A few such cells do not matter.
The second is a mesh whose cells are so thin or elongated that a path of fixed length crosses many more cells than the cell size suggests, so that the accumulated cell errors can dominate.
The third is a field that is not smooth on the scale of a cell, i.e.\ it changes appreciably within a single cell.
The fourth is a mesh whose edges stay strongly curved on the scale of a cell as the mesh is refined, for instance near the pole of a coordinate system that is singular there, if the angular spacing is not refined together with the radial one.

Several features that might be expected to cause trouble do not. Creases in the mesh, the pole of a longitude--latitude grid, including a field whose vorticity diverges there, and the corners of the cubed sphere, where three cells meet at a vertex,
all gave second-order convergence in our experiments. The reason is that each cell is treated on its own and never compared with its neighbours, so the mimetic interpolation avoids the need for special handling of these features, e.g.~\cite{Mouallem-et-al2023} for panel edges and~\cite{Zerroukat-Allen2022} for cube corners.
Our result is an upper bound: for particular end points the errors cancel, and the observed rates of such paths may look irregular and should not be read as convergence rates.
The analysis covers line integrals only, not pointwise values such as the wind components at a pole, and only the lowest-order interpolant in two dimensions. Higher-order elements, fluxes through faces and three dimensions are left for future work.

\bibliographystyle{etna}
\bibliography{references}

\end{document}